\documentclass[11pt,reqno]{amsart}
\usepackage[T1]{fontenc}
\PassOptionsToPackage{letterpaper,textwidth=6.08in,textheight=8.78in,centering}{geometry}
\usepackage{amsmath,amssymb,amsthm,geometry,hyperref,tikz}
\usepackage{lmodern,microtype}
\definecolor{curveblue}{HTML}{006BFF}
\definecolor{curvegreen}{HTML}{00B34A}
\definecolor{curvered}{HTML}{F02D3A}
\definecolor{curvepink}{HTML}{EC3CA5}
\definecolor{curvepurple}{HTML}{8B3FE4}
\definecolor{curveturquoise}{HTML}{00B8C4}
\hypersetup{colorlinks=true,citecolor=blue,linkcolor=blue,urlcolor=blue,
 pdftitle={Diffeomorphisms between Horikawa surfaces on the Noether line},
 pdfauthor={Anar Akhmedov and Ludmil Katzarkov},
 pdfsubject={Smooth classification of Horikawa surfaces},
 pdfkeywords={Horikawa surfaces, Lefschetz fibrations, torus twists, canonical class}}
\newtheorem{theorem}{Theorem}[section]
\newtheorem{lemma}[theorem]{Lemma}
\newtheorem{proposition}[theorem]{Proposition}
\newtheorem{corollary}[theorem]{Corollary}
\newtheorem*{mainthm}{Theorem A}
\newtheorem*{sympthm}{Theorem B}
\newtheorem*{lagthm}{Theorem C}
\newtheorem*{rulingcor}{Corollary D}
\theoremstyle{remark}

\newcommand{\F}{\mathbb F}
\newcommand{\PP}{\mathbb P}
\newcommand{\Z}{\mathbb Z}
\newcommand{\Mod}{\operatorname{Mod}}
\newcommand{\PD}{\operatorname{PD}}
\newcommand{\Xs}{X_{\mathrm{sp}}}
\newcommand{\Xg}{X_{\mathrm{gen}}}
\title[Diffeomorphisms between Horikawa surfaces]{Diffeomorphisms between Horikawa surfaces\\ on the Noether line}
\author{Anar Akhmedov}
\address{School of Mathematics, University of Minnesota, Minneapolis, MN 55455, USA}
\curraddr{Visiting Scholar, Department of Mathematics, Harvard University, 1 Oxford Street, Cambridge, MA 02138, USA}
\email{akhmedov@umn.edu, akhmedov@math.harvard.edu}
\author{Ludmil Katzarkov}
\address{Department of Mathematics, University of Miami, Ungar Building, 1365 Memorial Drive, Coral Gables, FL 33146, USA}
\curraddr{Simons Center for Geometry and Physics, Stony Brook University, Stony Brook, NY 11794-3636, USA}
\email{Ludmil.Katzarkov@scgp.stonybrook.edu, l.katzarkov@miami.edu}
\subjclass[2020]{Primary 57K40; Secondary 14J29, 53D35, 57R65.}
\keywords{Horikawa surface, Lefschetz fibration, torus twist, rim torus, Lagrangian sphere}
\date{November 20, 2026}
\begin{document}
\begin{abstract}
For every \(m\ge1\) we construct an orientation-preserving diffeomorphism between Horikawa surfaces of the two deformation types with \(K^2=16m\). It preserves the integral canonical class and sends the genus-two fiber class to the sum of the other fiber class and a signed rim torus class.

For the pair with \(K^2=16\), the canonical pencil factorizations are Hurwitz equivalent on the integral first homology of the fiber. On the general member of this pair there are an embedded symplectic sphere \(D\) and an embedded symplectic genus-two surface \(G\) that meet once positively and satisfy \(K=\PD(2[D]+7[G])\). On this surface, embedded Lagrangian spheres realize every integral ruling degree, and their classes generate \(K^\perp\) over \(\Z\).
\end{abstract}
\maketitle

\section{Introduction}\label{sec:intro}
In 1976 Horikawa classified minimal surfaces of general type on the Noether line \(K^2=2p_g-4\) \cite{Horikawa}. Two deformation types occur precisely when \(K^2\) is a positive multiple of eight. When \(K^2\equiv8\pmod{16}\), Horikawa distinguished them by the parity of their intersection forms \cite{Horikawa,RR}. When \(K^2=16m\), the surfaces are simply connected and have isomorphic odd intersection forms. Freedman's theorem then gives an orientation-preserving homeomorphism \cite[Theorem~1.5, p.~368]{Freedman}. Horikawa asked whether these surfaces are diffeomorphic. Stern listed the question as Problem~4.101(A) in Kirby's list \cite{KirbyProblems}. We construct an orientation-preserving diffeomorphism for every \(m\ge1\). It preserves the integral canonical class and carries the genus-two fiber class to the fiber class of the other surface plus a primitive rim torus class.

Write \(r=2m+1\). The special surface \(\Xs(r)\) is the double cover of the Hirzebruch surface \(\F_{2r}\) branched along the negative section and a smooth member of \(|5S_+|\), where \(S_+\) is a section of square \(2r\) disjoint from the negative section. The general surface \(\Xg(r)\) is the double cover of \(\PP^1\times\PP^1\) branched along a smooth curve of bidegree \((6,4r)\). The rulings lift to genus-two fibrations with regular fibers \(F_{\rm sp}\) and \(F_{\rm gen}\), respectively. We write \(K_X\) for the integral first Chern class of the canonical bundle.

\begin{mainthm}
For every \(m\ge1\) and \(r=2m+1\), there is an orientation-preserving diffeomorphism \(\Phi:\Xs(r)\to\Xg(r)\) such that
\[
 \Phi^*K_{\Xg}=K_{\Xs},\qquad
 \Phi_*[F_{\rm sp}]=[F_{\rm gen}]\pm[T].
\]
Here \(T\) is a rim torus in the fiber sum defining the target. Its integral homology class is primitive and of infinite order.
\end{mainthm}

Both surfaces are genus-two fiber sums of the same two summands.\footnote{For applications of genus-two fiber sums to exotic symplectic four-manifolds homeomorphic to \(\mathbb{CP}^2\#k\,\overline{\mathbb{CP}}^{\,2}\), see \cite{AkhmedovSmall} for \(k=5\), \cite{AkhmedovParkSmall} for \(k=3\), and \cite{AkhmedovParkOdd} for \(k=2,4\).} Removing a regular fiber neighborhood from each summand gives two pieces with common boundary \(Y=\Sigma\times S^1\), where \(\Sigma\) is a regular fiber. Changing the gluing of these pieces by a Dehn twist about a simple closed curve \(c\subset\Sigma\) takes the special fibration to the general one. Auroux described this change for \(K^2=16\) \cite[\S4.1]{AurouxPencils}. Section~\ref{sec:models} gives the description for every \(m\). The class \([F_{\rm sp}]\) is characteristic, whereas \([F_{\rm gen}]\) is noncharacteristic (Proposition~\ref{prop:characteristic}). Thus no homeomorphism between the two surfaces can identify their regular fiber classes. For the first pair (\(K^2=16\), \(p_g=10\)), Fuller computed the two distinct monodromies~\cite{Fuller}. Auroux distinguished the pullback lattices of the two ruled bases and showed that no diffeomorphism can identify the fiber classes \cite[Proposition~2.11 and the discussion following it]{AurouxPencils}. The two surfaces have the same Seiberg--Witten invariants \cite{FM}. Their Donaldson polynomials also agree, as Stern notes in \cite[Problem~4.101]{KirbyProblems}. In his survey of the smooth classification problem, Donaldson discussed the \(K^2=16\) pair and explicitly raised the possibility of constructing a diffeomorphism \cite[\S5.1.1, pp.~54--55]{DonaldsonSurvey}.

To compare the two gluings, consider the torus \(T=c\times S^1\subset Y\). Let \(\theta\) denote the base circle and \(D_v\) the torus twist in the integral direction \(v\). The boundary identity
\[
                         D_{\theta+c}\,D_\theta^{-1}=D_c
\]
reduces the proof to extending one twist over each summand. A ramification section supplies a disk for the slope \(\theta\) on one side. On the other side, the capped planar surface gives a disk of slope \(\theta-c\) and relative framing \(-1\). The deck involution preserves the marked torus, fixes \(\theta\), and reverses \(c\), giving a disk of slope \(\theta+c\) with the same framing. The planar surface joins \(2m\) disks obtained from vanishing thimbles and sections. Its framing contribution is \(2m-1\), and the caps contribute \(-2m\), giving the relative framing required by Gompf's torus-twist extension theorem \cite{Gompf}.

Fintushel and Stern constructed Horikawa surfaces by rationally blowing down two disjoint configurations in an elliptic surface \cite[Lemma~7.3]{FSBlowdowns}. Lee and Park realized this construction by \(\mathbb Q\)-Gorenstein smoothing \cite{LeePark}. By Manetti's theorem, the smooth fibers of two \(\mathbb Q\)-Gorenstein smoothings of the same normal projective surface with only \(T\)-singularities are orientation-preservingly diffeomorphic \cite[Theorem~1.5]{Manetti}. For \(K^2=16m\), Monreal, Negrete and Urz\'ua showed that if a normal stable limit has only \(T\)-singularities and at least one is non-Du Val, its \(\mathbb Q\)-Gorenstein smoothings lie in the component whose general member has canonical image \(\F_0\) \cite[Theorems~5.8 and~5.12]{MNU}. A surface with only Du Val singularities already lies in the classical Gieseker locus, where the components are disjoint \cite[Theorem~2.5(iii)]{RR}. Rana and Rollenske found common nonnormal limits of the two components in the stable compactification \cite[Theorem~A]{RR}.

In subsequent joint work with Denis Auroux~\cite{AAKCanonical}, we prove that the canonical symplectic forms are symplectomorphic for every \(m\geq 1\) with \(K^2=16m\). For the first pair, with \(K^2=16\), Auroux related the two forms by Luttinger surgery and showed that the genus-seventeen canonical pencils have isomorphic monodromy groups \cite[Theorems~1.2, 1.3 and~4.3]{AurouxPencils}. Propositions~\ref{prop:pencil-tail} and~\ref{prop:pencil-quotient} compare the ordered factorizations of these pencils. Their actions are Hurwitz equivalent on integral first homology and on the two-step nilpotent quotient of the fundamental group of the pencil fiber with its sixteen boundary circles. Hurwitz equivalence in the full boundary-fixing mapping class group remains open.

On \(\Xs(3)\) the ramification section is a sphere of square \(-3\) meeting a regular fiber once. Using Auroux's surgery, we construct corresponding symplectic surfaces on \(\Xg(3)\).

\begin{sympthm}
Let \(X=\Xg(3)\) carry its canonical symplectic form, let \(F=[F_{\rm gen}]\), and let \(\tau\in H_2(X;\Z)\) be the class of the oriented core in Auroux's surgery description. For every odd integer \(\ell\) there are an embedded symplectic sphere \(D_\ell\) and an embedded symplectic genus-two surface \(G_\ell\) meeting transversely in one positive point, with
\[
       [G_\ell]=F+\ell\tau,\qquad K_X=\PD(2[D_\ell]+7[G_\ell]).
\]
Their squares are \(-3\) and \(0\), respectively. For even \(\ell\) the class \(\PD^{-1}K_X-7(F+\ell\tau)\) is not divisible by two.
\end{sympthm}

Section~\ref{sec:winding} proves Theorem~B directly in the surgery exterior. The parity of \(\ell\) follows from Proposition~\ref{prop:characteristic} together with the surgery relation in Section~\ref{sec:winding}. Since \(D_\ell\cdot G_\ell=1\), the class \([G_\ell]\) is primitive and \(K_X-2\PD[D_\ell]\) has divisibility exactly seven.

Donaldson suggested comparing the homology classes of embedded Lagrangian spheres on the two surfaces. Auroux stated the conjecture that on each surface these classes span the orthogonal complement of the pullback lattice of the ruled base \cite[Remark~2.12]{AurouxPencils}. His search for matching paths on the special surface produced immersed spheres, and he asked whether matching paths could give embedded spheres outside this orthogonal complement on either surface \cite[\S8, Question~8.2]{AurouxPencils}.

For \(X=\Xg(3)\), write \(K_X^\perp=\{a\in H_2(X;\Z):\langle K_X,a\rangle=0\}\). The ruling degree of an oriented surface \(L\subset X\) is \(F\cdot[L]\).

\begin{lagthm}
On \(\Xg(3)\), with any canonical K\"ahler form, the classes of embedded Lagrangian spheres generate \(K_X^\perp\) over \(\Z\). For each \(n\in\Z\) there is an oriented embedded Lagrangian sphere of ruling degree \(n\).
\end{lagthm}

The fiber class belongs to the pullback lattice; hence a Lagrangian sphere of ruling degree one lies outside its orthogonal complement. For each \(m\ge1\), Theorem~\ref{th:sections} constructs a branch curve for which the genus-two ruling on \(\Xg(2m+1)\) has two Lagrangian sections.

In the remarks to Problem~4.101(B), Stern asks whether, for general branch bidegrees, every orientation-preserving self-diffeomorphism of a double cover of \(\PP^1\times\PP^1\) preserves the pullbacks of the two ruling classes up to sign \cite{KirbyProblems}. For branch bidegree \((6,12)\), a Dehn twist about a Lagrangian sphere of ruling degree one moves both classes outside their original plane.

\begin{rulingcor}\hypertarget{ruling-corollary}{}
Let \(\pi:X\to\PP^1\times\PP^1\) be the double cover branched along a smooth curve of bidegree \((6,12)\), and let \(\omega\) be any canonical K\"ahler form on \(X\). The plane \(\pi^*H^2(\PP^1\times\PP^1;\mathbb Q)\) has infinite orbit under \(\operatorname{Symp}(X,\omega)\). The subgroup of \(H^2(X;\Z)\) fixed by all symplectomorphisms of \((X,\omega)\) is \(\Z K_X\).
\end{rulingcor}

The \hyperlink{ruling-proof}{proof of Corollary~D} is in Section~\ref{sec:lagrangian}. On the special surface \(\Xs(3)\) every Lagrangian sphere has even ruling degree. By the canonical symplectomorphism of \cite{AAKCanonical}, at least one such sphere has degree \(2\) modulo \(4\) (Corollary~\ref{cor:special-degree}).

\section{The ruled surfaces and their genus-two fibrations}\label{sec:models}
Let \(S\) be the negative section of \(\F_e\), and let \(f\) be the class of a ruling fiber. Then \(S^2=-e\), \(S\cdot f=1\), \(f^2=0\), and \(S_+\sim S+ef\). The canonical class is \(-2S-(e+2)f\). For a double cover \(\pi\) with smooth branch divisor \(2M\), the formulas
\[
 K_X=\pi^*(K_{\F_e}+M),\qquad
 \pi_*\mathcal O_X=\mathcal O_{\F_e}\oplus\mathcal O_{\F_e}(-M)
\]
determine \(K_X^2\) and \(p_g\). On \(\F_{2r}\) the branch class is \(6S+10r f\). On \(\F_0\) it is \(6H+4r f\), where \(H\) is a square-zero section. Thus
\begin{equation}\label{eq:canonical}
 K_{\Xs}=\pi_{\rm sp}^*(S+(3r-2)f),\qquad
 K_{\Xg}=\pi_{\rm gen}^*(H+(2r-2)f).
\end{equation}
For \(r\ge3\) both divisors on the bases are ample. Both surfaces have \(K^2=8(r-1)\). For the special cover the two summands in the ruling pushforward of \(\mathcal O(S+(3r-2)f)\) have degrees \(3r-2\) and \(r-2\), giving \(p_g=4r-2\). The same value on \(\F_0\) is \(h^0(\mathcal O(H+(2r-2)f))=2(2r-1)\). The \(\F_0\) family gives representatives of the general component, which also contains other ruled-surface strata. The \(\F_{2r}\) family gives representatives of the special component in Horikawa's classification \cite[Theorem~2.5(iii), p.~573]{RR}. Within each branch system the smooth members form a connected Zariski-open set. In a smooth family of these double covers the ruling pulls back the point class of the fixed base to the fiber class on every surface. Parallel transport thus preserves this class. We may take the branch curves simply ramified over the ruling, with distinct critical values.

\subsection*{From the branch divisor to a vanishing cycle}
\begin{figure}[htbp]
\centering
\begin{tikzpicture}[x=1cm,y=1cm,font=\small,
    strand/.style={draw=curveblue,line width=.95pt,line cap=round},
    ruling/.style={draw=curvegreen,densely dashed,line width=.65pt}]
  \begin{scope}
    \node at (2.3,2.54) {The limiting divisor on \(\F_{2r}\)};
    \draw[ruling] (.74,-.07)--(.74,2.27);
    \node[below,text=curvegreen] at (.74,-.07) {\(f\)};
    \draw[curvered,line width=1.35pt] (0,2.06)--(4.6,2.06);
    \node[right,text=curvered] at (4.62,2.06) {\(S\)};
    \fill (.74,2.06) circle[radius=1.6pt];
    \node[below right,inner sep=1.7pt] at (.74,2.06) {\(w_6\)};
    \draw[strand] (0,1.63) .. controls (1.5,1.54) and (3,1.60) .. (4.6,1.68);
    \draw[strand] (0,1.35)--(4.6,.76);
    \draw[strand] (0,.76)--(4.6,1.35);
    \draw[strand] (0,.50) .. controls (1.45,.55) and (3.12,.47) .. (4.6,.54);
    \draw[strand] (0,.19) .. controls (1.48,.10) and (3.14,.20) .. (4.6,.15);
    \draw[black!70,line width=.65pt] (2.30,1.055) circle[radius=.18];
  \end{scope}
  \begin{scope}[shift={(8.7,1.09)}]
    \node at (0,1.45) {A nearby smooth five-section};
    \draw[ruling] (-.51,-.85)--(-.51,.96);
    \draw[ruling] (.51,-.85)--(.51,.96);
    \draw[strand] (-1.73,.84) .. controls (-1.12,.62) and (-.51,.30) .. (-.51,0)
        .. controls (-.51,-.30) and (-1.12,-.62) .. (-1.73,-.84);
    \draw[strand] (1.73,.84) .. controls (1.12,.62) and (.51,.30) .. (.51,0)
        .. controls (.51,-.30) and (1.12,-.62) .. (1.73,-.84);
    \fill[curvered] (-.51,0) circle[radius=1.9pt];
    \fill[curvered] (.51,0) circle[radius=1.9pt];
    \node[below] at (-.51,-.86) {\(t_-\)};
    \node[below] at (.51,-.86) {\(t_+\)};
  \end{scope}
\end{tikzpicture}
\caption{The branch divisor \(S\sqcup C_5\) on \(\F_{2r}\). Left: five sections in a nodal limit of \(C_5\). Right: the two simple tangencies in a real slice of the smoothing. The point of the fiber on \(S\) is fixed by every branch permutation.}\label{fig:special-branch}
\end{figure}
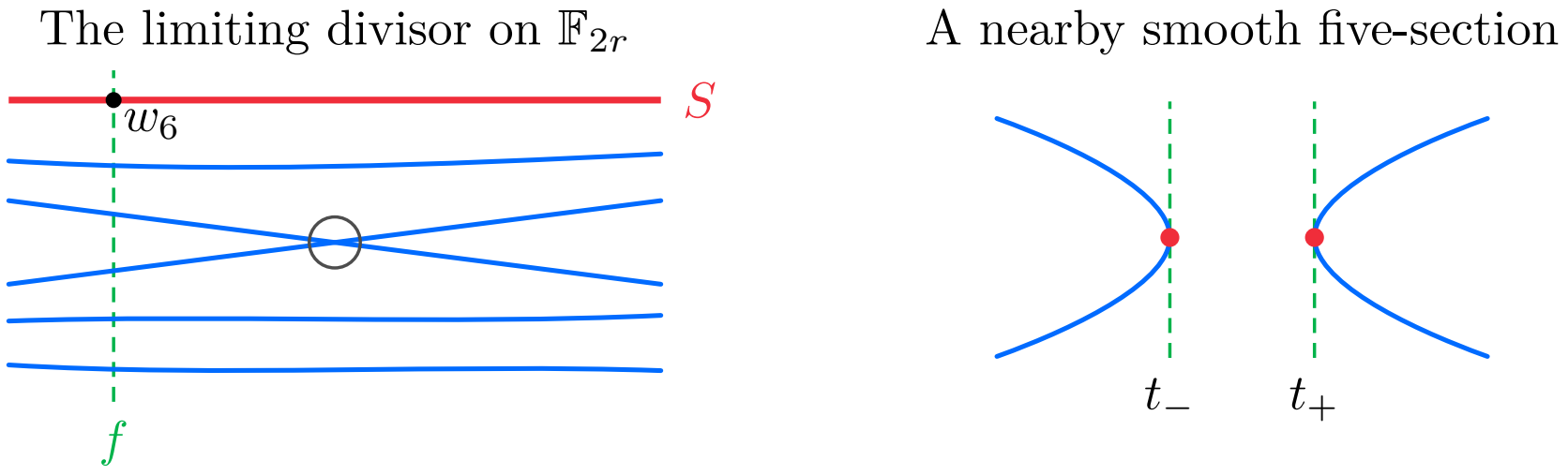

On \(\F_{2r}\) the branch divisor has two components, the negative section \(S\) and a five-section \(C_5\in |5S_+|\). Their intersection number is zero. To see the ramification of \(C_5\), degenerate it to five general sections in \(|S_+|\). Each pair meets \(S_+^2=2r\) times, giving \(20r\) ordinary nodes in distinct fibers. Near a node choose a base coordinate \(t\) and a fiber coordinate \(v\) such that the two sections are \(v=\pm t\). In the smoothing \(v^2=t^2-\epsilon\), the two branch values of the projection are \(t_\pm=\pm\sqrt{\epsilon}\) (Figure~\ref{fig:special-branch}). A small general smoothing therefore has \(40r\) simple tangencies. The sixth branch point lies on \(S\) and is fixed by the braid monodromy.

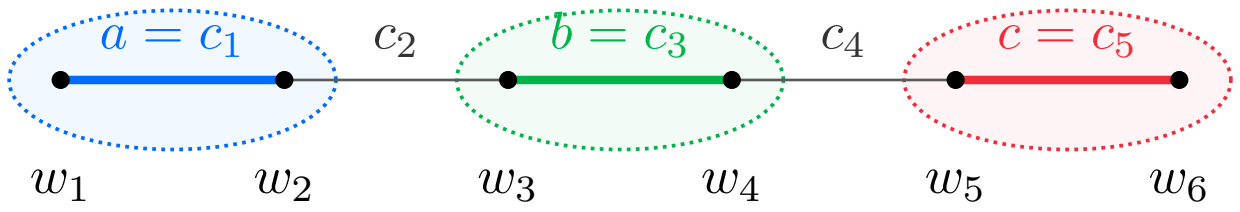
\begin{figure}[htbp]
\centering
\begin{tikzpicture}[x=1.48cm,y=1cm,font=\small]
\foreach \x/\col in {.5/curveblue,2.5/curvegreen,4.5/curvered}{
  \draw[fill=\col!5,draw=\col,densely dotted,line width=.7pt]
    (\x,0) ellipse [x radius=.73,y radius=.46];
}
\draw[black!65,line width=.5pt] (0,0)--(5,0);
\foreach \x/\d/\col in {0/a/curveblue,2/b/curvegreen,4/c/curvered}{
  \draw[\col,line width=1.6pt,line cap=round] (\x,0)--(\x+1,0);
  \node[above,text=\col] at (\x+.5,.02) {\(\d=c_{\the\numexpr\x+1\relax}\)};
}
\foreach \x/\i in {1.5/2,3.5/4}{
  \node[above,text=black!80] at (\x,.02) {\(c_{\i}\)};
}
\foreach \x/\i in {0/1,1/2,2/3,3/4,4/5,5/6}{
  \fill (\x,0) circle[radius=1.7pt];
  \node[below] at (\x,-.46) {\(w_{\i}\)};
}
\end{tikzpicture}
\caption{The five arcs in the quotient sphere, labeled by their lifts. The heavy arcs give \(a,b,c\). The complement of the three disks bounded by the dotted circles lifts to two pairs of pants. For the special cover, \(w_6\) lies on the negative section.}\label{fig:chain}
\end{figure}

At a simple tangency the smooth branch curve has local equation \(u^2=t\). A positive circuit about \(t=0\) interchanges the two points by a positive half-twist. The double cover has equation \(z^2=u^2-t\), or \((u-z)(u+z)=t\). Thus the inverse image of the arc between the two points is the vanishing circle of a positive Lefschetz singularity. To specify the ordered factorization, identify a regular genus-two fiber \(\Sigma\) with the double cover of the sphere branched at \(w_1,\ldots,w_6\), with \(w_6\) on the negative section \(S\) in the special model. Let \(c_i\) be the lift of the arc from \(w_i\) to \(w_{i+1}\) in Figure~\ref{fig:chain}, and let \(t_i=t_{c_i}\) be its positive Dehn twist. Adjacent curves meet once, and all other pairs are disjoint. We compose from right to left. In a factorization a power denotes repetition of the ordered list of twists. Set
\[
                    a=c_1,\qquad b=c_3,\qquad c=c_5,\qquad
                    L=(t_4t_3t_2t_1)^{10}.
\]
The three disjoint curves \(a,b,c\) will serve as the boundary curves in the disk construction.

Let \(A\to D^2\) be the genus-two Lefschetz fibration with word \(L\). Let \(B_N\to D^2\) have word \(L^N\), with identity fiber identifications between blocks. A vanishing path from a marked regular value to the critical value sweeps its vanishing circle into an embedded disk, the thimble.

We fix the marking of \(A\) using the following double-cover model. Take the double cover of \(\F_2\) branched over \(S\) and a disjoint smooth five-section in \(|5S_+|\). Remove the inverse image of a closed regular base disk \(E\), retaining its boundary. In the marking of \cite[\S4.1]{AurouxPencils}, the finite branch arcs give two groups of braid factors, each \((\sigma_1\sigma_2\sigma_3\sigma_4)^5\) in Auroux's order of composition. Lifting the half-twists gives the forty factors of \(L\) in our convention. In this marking, the vanishing circles are identified, including \(a\) and \(b\). The point \(w_6\) lies on the negative branch section. Its preimage \(p_\infty\in c\) belongs to the ramification section. The four-chain relation on the once-bordered fiber identifies \(L\) with the positive boundary twist. It has product one on the closed fiber \cite[\S4.2, pp.~408--409]{CO}.

Fix a marked fiber over \(\partial E\) and trivialize the fibration over the whole disk \(E\) by parallel transport along a contraction to that fiber, using a deck-invariant horizontal distribution. Since parallel transport commutes with the involution and preserves the distinguished section, the deck map is \(\iota\times\mathrm{id}\), the section is constant at \(p_\infty\), and a fixed nonzero vector in \(T_{p_\infty}\Sigma\) gives a pushoff extending over the cap. We use this fixed trivialization and its pullbacks for all boundary identifications, including the torus \(c\times S^1\).

\subsection*{Monodromy factorizations and partial conjugation}
The special fibration has word \(L^r\). To see the gluing marks as well as the word, take a cyclic degree-\(r\) base change of the closed \(\F_2\) model, totally ramified at two regular values in the interior of \(E\). The complementary disk has \(r\) disjoint lifts with their original fiber identifications. The inverse image of \(E\) is a connected planar surface with \(r\) boundary circles and Euler characteristic \(r-2(r-1)=2-r\). The bundle over it is a product pulled back from \(E\). Reading the vanishing paths through this product gives \(r\) successive copies of \(L\).

The ruled surface pulls back to \(\F_{2r}\), since \(\mathcal O(2)\) pulls back to \(\mathcal O(2r)\). The negative section pulls back to the negative section, and the finite branch divisor to a member of \(|5S_+|\). The original five-section is connected because its transpositions generate \(S_5\). It is transverse to the fibers over both ramification values. Its pullback is smooth, and a small loop on the original five-section around any of these intersections induces a full \(r\)-cycle in the cyclic cover. The resulting connected branch curve, together with the negative section, defines \(\Xs(r)\).

We conjugate the factors of the last block by \(g=t_5^{-1}\) on the marked fiber, retaining the original marking on the first \(r-1\) blocks. Under conjugation \(g t_d g^{-1}=t_{g(d)}\). Since \(c_5\) is disjoint from \(c_1,c_2,c_3\), the only vanishing cycle that changes is \(c_4\), whose image is \(c_4'=t_5^{-1}(c_4)\). The two ordered factorizations are
\begin{equation}\label{eq:words}
 L^r \qquad\text{and}\qquad L^{r-1}L',
 \qquad L'=(t_{c_4'}t_3t_2t_1)^{10}.
\end{equation}
On the quotient sphere the half-twist under \(t_5^{-1}\) exchanges \(w_5\) and \(w_6\); hence the arc under \(c_4'\) runs from \(w_4\) to \(w_6\). The unchanged blocks generate \(S_5\) on \(\{1,\ldots,5\}\), and the additional transposition \((4\,6)\) enlarges the permutation group to \(S_6\). The braid relation gives \(t_{c_4'}=t_5^{-1}t_4t_5=t_4t_5t_4^{-1}\), hence \(t_5=t_4^{-1}t_{c_4'}t_4\). Since the unchanged blocks contain \(t_1,\ldots,t_4\), the monodromy of the reglued fibration contains all five standard generators of the genus-two mapping class group. Both words have product one on the closed fiber and consist of positive twists about nonseparating curves.

\begin{figure}[htbp]
\centering
\begin{tikzpicture}[x=.84cm,y=1cm,font=\small,
    level/.style={draw=curveblue,line width=.8pt},
    moving/.style={draw=curvered,line width=1.25pt,line cap=round}]
  \begin{scope}
    \node at (2.05,2.62) {The grid on \(\F_0\)};
    \foreach \x in {.48,1.27,3.60}{
      \draw[curvegreen,densely dashed,line width=.85pt] (\x,-.10)--(\x,2.20);
    }
    \draw[moving] (0,2.00)--(4.1,2.00);
    \node[left,text=curvered] at (0,2.00) {\(H_1\)};
    \foreach \y in {.15,.52,.89,1.26,1.63}
      \draw[level] (0,\y)--(4.1,\y);
    \node[below] at (.48,-.08) {\(f_1\)};
    \node[below] at (1.27,-.08) {\(f_2\)};
    \node[below] at (2.41,-.08) {\(\cdots\)};
    \node[below] at (3.60,-.08) {\(f_{4r}\)};
  \end{scope}
  \draw[->,black!60,line width=.6pt] (4.29,1.06)--(4.93,1.06);
  \begin{scope}[shift={(5.16,0)}]
    \node at (2.42,2.62) {The section \(H+4rf\)};
    \foreach \y in {.28,.66,1.04,1.42,1.80}
      \draw[level] (0,\y)--(4.83,\y);
    \draw[moving] (.69,-.02)--(3.84,2.17);
    \foreach \y in {.28,.66,1.04,1.42,1.80}
      \draw[black!75,fill=white,line width=.55pt] ({.69+3.15*(\y+.02)/2.19},\y)
           circle[radius=1.6pt];

  \end{scope}
  \draw[->,black!60,line width=.6pt] (10.18,1.06)--(10.82,1.06);
  \begin{scope}[shift={(11.08,0)}]
    \node at (2.42,2.62) {The smooth six-section};
    \pgfmathsetmacro{\slope}{2.19/3.15}
    \pgfmathsetmacro{\radx}{.25}
    \pgfmathsetmacro{\rady}{\slope*\radx}
    \foreach \y in {.28,.66,1.04,1.42,1.80}{
      \pgfmathsetmacro{\mid}{.69+(\y+.02)/\slope}
      \draw[level] (0,\y)--({\mid-\radx},\y)
         .. controls ({\mid+.01},\y) and ({\mid+.05},{\y+.05*\slope})
         .. ({\mid+\radx},{\y+\rady});
      \draw[level] ({\mid-\radx},{\y-\rady})
         .. controls ({\mid-.05},{\y-.05*\slope}) and ({\mid-.01},\y)
         .. ({\mid+\radx},\y)--(4.83,\y);
    }
    \foreach \low/\high in {-.02/.28,.28/.66,.66/1.04,1.04/1.42,1.42/1.80,1.80/2.17}{
      \pgfmathsetmacro{\aa}{\low > 0 ? \low+\rady : \low}
      \pgfmathsetmacro{\bb}{\high < 2 ? \high-\rady : \high}
      \draw[level] ({.69+(\aa+.02)/\slope},\aa)--({.69+(\bb+.02)/\slope},\bb);
    }
  \end{scope}
\end{tikzpicture}
\caption{A degeneration of the branch curve on \(\F_0\). Smoothing \(H_1\) against the vertical fibers gives the red section in the middle. One of its \(4r\) crossings with each blue section is shown. The right panel shows the real slice of the local smoothing \(v(v-t)=\delta\), with \(\delta>0\). Its two branch values \(t=\pm 2i\sqrt{\delta}\) lie off the real axis. All six sheets belong to the same branch component.}\label{fig:general-branch}
\end{figure}
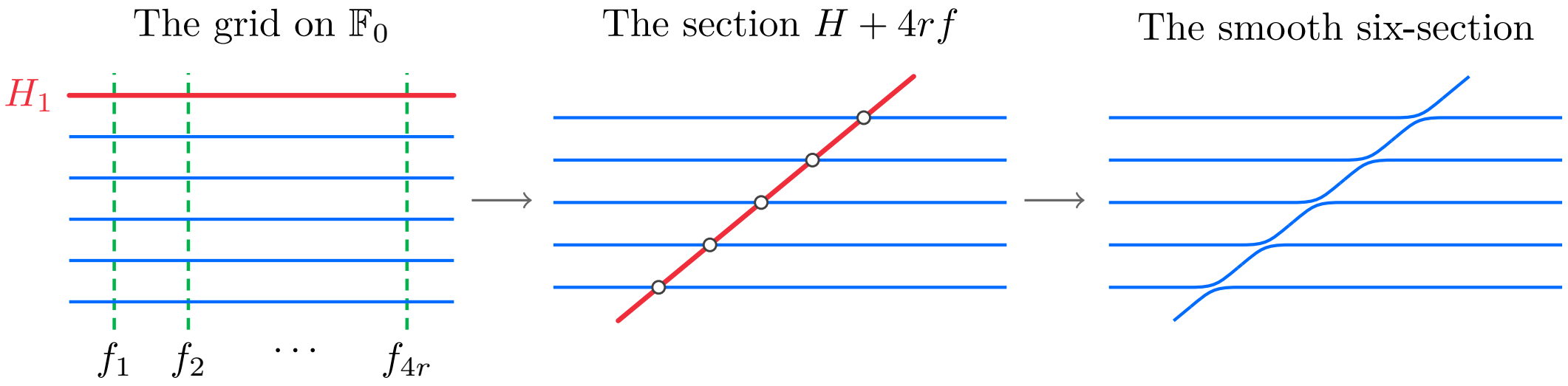

On \(\F_0\), degenerate a branch divisor of class \(6H+4rf\) to six disjoint sections \(H_i\) of class \(H\) and \(4r\) ruling fibers \(f_j\) (Figure~\ref{fig:general-branch}). First smooth \(H_1\cup\bigcup_j f_j\) to a section of class \(H+4rf\). It meets each of the other five sections transversely in \(4r\) points for a general choice. Smoothing these \(20r\) nodes joins all six sheets and gives the same count of \(40r\) tangencies as on \(\F_{2r}\). For a smooth branch curve of bidegree \((6,2)\), Auroux identifies the monodromy factorization of the induced genus-two fibration with the word \(W_0\) below \cite[Lemma~3.1]{AurouxSums}.

The two standard words in the genus-two classification are
\[
 W_0=(t_1t_2t_3t_4t_5\,t_5t_4t_3t_2t_1)^2,\qquad
 W_1=(t_5t_4t_3t_2t_1)^6 .
\]
By Siebert and Tian \cite[Theorem~A, p.~960]{ST}, in Auroux's formulation \cite[Theorem~3.5, p.~6]{AurouxSums}, the transitive factorization \(L^{r-1}L'\) is Hurwitz equivalent, up to choice of marking, to \(W_0^kW_1^\delta\) with \(k\ge0\) and \(\delta\in\{0,1\}\). Since \(W_0\) has length \(20\) and \(W_1\) has length \(30\), the equality \(20k+30\delta=40r\) forces \(\delta=0\) and \(k=2r\). The word \(W_0^{2r}\) is realized by the double cover of \(\F_0\) branched over a smooth curve of bidegree \((6,4r)\) \cite[Lemma~3.1 and proof of Theorem~3.5]{AurouxSums}. Fix a fibration isomorphism between the reglued model and the ruling on \(\Xg(r)\), and denote by \(T\) the image of the rim torus \(c\times S^1\). Conjugating by \(t_5\) gives the same permutation calculation and the same closed isomorphism type. At \(r=3\) the two standard words are \(L^3\) and \(W_0^6\), Fuller's factorizations for the first pair \cite[Proposition~2.9, p.~2182]{AurouxPencils}. The partial conjugation in this case is described in \cite[\S4.1]{AurouxPencils}.

Each word has \(40r\) vanishing cycles, all nonseparating. Thus \(e(X)=2e(\Sigma)+40r=40r-4\), and Matsumoto's signature formula \cite{Matsumoto}, in the form given by Smith \cite[(5.2), p.~226]{SmithHodge}, yields \(\sigma(X)=-\tfrac35(40r)=-24r\). A regular neighborhood of the chain \(c_1\cup\cdots\cup c_4\) is the double cover of a disk containing the first five branch points. Its complement is a disk, since it covers a disk branched at the sixth point alone. The curves \(c_1,\ldots,c_4\) normally generate \(\pi_1(\Sigma)\) and occur as vanishing cycles in a common block \(L\) of both factorizations. By van Kampen's theorem, both surfaces are simply connected. Since \(q=0\), we obtain \(\chi(\mathcal O_X)=(e+\sigma)/4=4r-1\) and \(p_g=4r-2\). Both surfaces give the same point on the Noether line,
\[
                   K_X^2=2e+3\sigma=8r-8=2p_g-4.
\]
Their Betti numbers are \(b_2^+=8r-3\) and \(b_2^-=32r-3\). For \(r=3\) each fibration has \(120\) singular fibers and \((p_g,K_X^2,e,\sigma)=(10,16,116,-72)\).
\section{Framed disks in the basic Lefschetz fibration}\label{sec:handles}
For a proper disk \(D\subset W\) with \(\partial D\) on a torus \(T\subset\partial W\), let \(e_T(D)\) denote the Euler number of its oriented normal bundle relative to the torus pushoff. Straighten \(D\) in a boundary collar and use a vector field tangent to \(T\) and transverse to \(\partial D\). Reversing the field changes its angle by a constant half-turn; hence either side gives the same integer.

\begin{lemma}\label{lem:handles}
Let \(T^2\times R\subset W\), where \(R\) is a disk and \((T^2\times R)\cap\partial W=T^2\times J\) for a closed boundary arc \(J\). Fix \(z_0\in\operatorname{int}J\). Let two disjoint smoothly embedded disks meet the product only along their boundary circles, lying on distinct torus fibers over \(\partial R\setminus J\). Their interiors lie in \(\operatorname{int}W\), and they are collared normally to the attaching face. At each attaching foot, the relative framing is measured using the vector tangent to the torus fiber and transverse to the attaching circle. If their slopes \(\alpha,\beta\) meet once and both disks have torus-relative framing \(-1\), then one of \(\beta+\alpha,\beta-\alpha\) is the boundary slope of a smoothly and properly embedded disk in \(W\) with framing \(-1\) on the specified torus \(T^2\times\{z_0\}\).
\end{lemma}
\begin{proof}
We use the two disks as thimbles in an auxiliary genus-one Lefschetz fibration. Changing the vanishing paths gives a thimble of slope \(\beta\pm\alpha\) on the same marked torus \(T^2\times\{z_0\}\). We determine the smooth neighborhood by computing the two handle framings.

We thicken each disk to a 2-handle. Along its boundary, let \(n\) be the outward normal within the disk and \(t\) the positively oriented tangent. At the attaching foot the outward normal of the product is \(-n\). If \((n,t,e_1,e_2)\) orients \(W\), the knot-normal frame on the attaching face is therefore \((e_1,-e_2)\). Take \(e_1\) to extend over the disk and let the torus vector have winding \(k\) in the disk-normal frame. The handle coefficient measures \(e_1\) relative to the torus vector in the knot-normal frame, giving \(0-(-k)=k\). Reversing the orientation of either disk reverses both its tangent and normal orientations and preserves this integer. Orient the torus fiber and then orient \(R\) such that their product has the given orientation of \(W\). Both handles have fiber framing minus one in this common product.

Use the given \(T^2\times R\) as the regular part of a genus-one Lefschetz model. Attach two positive nodal sectors at the original feet, with the actual boundary circles as vanishing cycles. Each nodal handle has framing one less than the fiber framing \cite[\S1.3, p.~322]{AO}. The genus-one fibration with these two vanishing cycles is the one in \cite[Exercise~7.1 and Figure~7.2, p.~78]{Akbulut}.

To identify this model inside \(W\), take disjoint neighborhoods of the two attaching circles in the attaching face, both disjoint from \(T^2\times\overline J\). Parametrize each model circle by the corresponding disk boundary. The normal framings along that fixed knot have the same winding relative to the torus, by the preceding calculation, and hence are homotopic. After shrinking the attaching solid tori, the framed tubular neighborhood theorem gives an isotopy of their attaching maps supported in the chosen neighborhood. Extend each isotopy over a short collar of its foot. Attaching the two handles now identifies the model with a neighborhood of the product and the two disks by a map equal to the identity over \(J\), including the fiber and its torus pushoff at \(z_0\).

Choose both vanishing paths based at \(z_0\), with interiors in the interior of the enlarged base disk. Perform a Hurwitz move away from a short initial segment. For ordered factors \(X=t_\alpha,Y=t_\beta\), the Hurwitz move
\[
                (X,Y)\ \longmapsto\ (XYX^{-1},X)
\]
gives the vanishing cycle \(t_\alpha(\beta)\). In the other order use \((Y,X)\mapsto(X,X^{-1}YX)\). These moves preserve the product and keep the reference torus fixed. The new thimble ends on that torus in slope \(\beta\pm\alpha\), has fiber framing \(-1\), and meets \(\partial W\) only in its boundary.
\end{proof}

For an oriented curve \(d\subset\Sigma\), write \(T_d=d\times S^1\). In \(H_1(T_d;\Z)\) denote the class of \(d\times\{\theta_0\}\) by \(d\) and that of \(\{x_d\}\times S^1\), oriented by the base circle, by \(\theta\), where \(x_d\in d\). The slopes \(\theta\pm d\) traverse the base circle once and \(d\) once in the indicated direction. Reversing the orientation of \(d\) interchanges them.

\begin{proposition}\label{prop:one}
For \(d=a,b\), each slope \(\theta+d\) and \(\theta-d\) on \(d\times S^1\subset\partial A\) bounds a properly embedded disk of torus-relative framing \(-1\).
\end{proposition}
\begin{proof}
In the closed basic model over \(\F_2\), let \(R_\infty\) denote the ramification section. We have \(2R_\infty=\pi^*S\), hence \(4R_\infty^2=2S^2=-4\). A constant vertical vector along the section over the regular cap \(E\) extends across that cap. It follows that the remaining section disk \(D_\theta\subset A\), with boundary \(\{p_\infty\}\times S^1\), has framing \(-1\) for this vector. On the marked fiber at angle \(\theta_0\) choose a finite vanishing arc lifting to \(d\). Over the regular part of the vanishing path, an isotopy of the quotient sphere fixing \(w_6\) carries the five finite branch points and the vanishing arc. Along the vanishing path, the arc remains disjoint from \(w_6\) and collapses when the two finite branch points collide. Its lifts sweep out a thimble \(D_d\) disjoint from \(D_\theta\), with boundary \(d\times\{\theta_0\}\).

Take a collar \(Y\times[0,2h]\) with inward coordinate \(u\). Straighten the two disks simultaneously in this collar. In \(\Sigma\) choose annular coordinates \((s,v)\) with \(d=\{v=0\}\), and choose a parallel \(d'=\{v=v_1\}\). Join \(p_\infty\) to \((s_1,v_1)\in d'\) by an arc \(\gamma\) disjoint from \(d\), which is possible since \(d\) is nonseparating. Replace the section collar by
\[
   (\theta,u)\longmapsto\bigl(\gamma(\lambda(u)),\theta,u\bigr),
\]
where \(\lambda=1\) near \([0,h]\) and \(\lambda=0\) near \(2h\). Scaling \(\lambda\) from zero gives an isotopy disjoint from the thimble collar. Transport the original vertical vector along \(\gamma\) in such a way that it ends tangent to \(d'\). The transport is independent of \(\theta\); hence the winding number is unchanged. The section disk therefore retains framing \(-1\) with respect to the tangent pushoff on \(d'\times S^1\).

For the thimble, the fiber pushoff is normal to \(d\) within its marked fiber. In the nodal chart \(xy=t\), the real thimble is \((z,\bar z)\). The boundary tangent \((iz,-i\bar z)\) has complex multiple \((-z,\bar z)\) tangent to the fiber and normal to the vanishing circle. The complex structure reverses orientation from the thimble's tangent plane to its normal plane; hence the positive winding of the boundary tangent gives relative Euler number \(-1\). Transport out along the regular part of the vanishing path preserves the fiber framing. Along \(d\times\{\theta_0\}\), the fiber pushoff and \(\partial_\theta\) form a frame of the knot normal in \(Y\). A constant quarter-turn identifies their framings.

Use the \((s,\theta)\)-torus product over a small rectangle in \((v,u)\), with inner edge at \(u=h\) and outer edge at \(u=0\), as in Figure~\ref{fig:rect}. After truncation at \(u=h\), the two feet lie on the distinct tori over \((0,h)\) and \((v_1,h)\), with slopes \(d\) and \(\theta\), respectively. The remaining disk interiors lie on the inner side, with disjoint neighborhoods. The outer torus at \((0,0)\) is the original \(d\times S^1\) in \(Y\). Lemma~\ref{lem:handles} gives one of the slopes \(\theta+d\) and \(\theta-d\) on this torus.

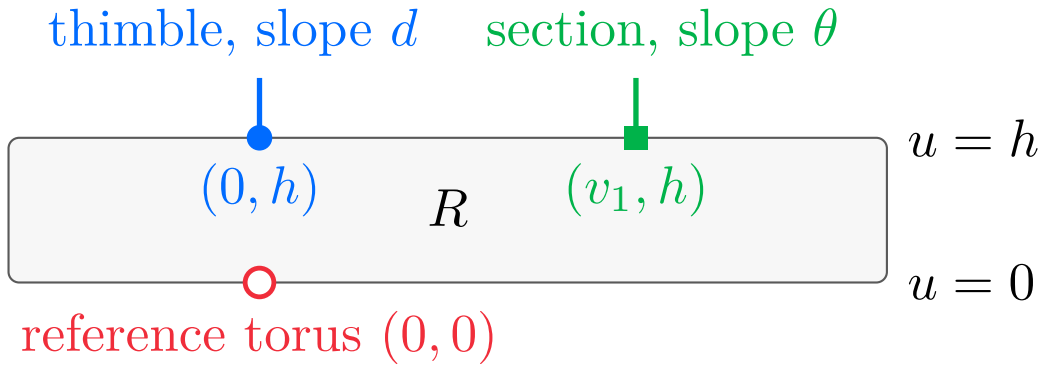
\begin{figure}[ht]
\centering
\begin{tikzpicture}[x=.83cm,y=.66cm,font=\small]
\draw[rounded corners=2pt,fill=black!3,draw=black!65] (0,0) rectangle (7,1.45);
\draw[curveblue,line width=1pt] (2,1.45)--(2,2.05)
  node[above,text=curveblue,xshift=-5pt] {thimble, slope \(d\)};
\draw[curvegreen,line width=1pt] (5,1.45)--(5,2.05)
  node[above,text=curvegreen,xshift=5pt] {section, slope \(\theta\)};
\fill[curveblue] (2,1.45) circle[radius=2.4pt];
\node[rectangle,fill=curvegreen,inner sep=0pt,minimum size=4.5pt] at (5,1.45) {};
\draw[curvered,line width=.9pt,fill=white] (2,0) circle[radius=2.7pt];
\node[right] at (7,1.45) {\(u=h\)};
\node[right] at (7,0) {\(u=0\)};
\node[below,text=curveblue] at (2,1.40) {\((0,h)\)};
\node[below,text=curvegreen] at (5,1.40) {\((v_1,h)\)};
\node[below,text=curvered] at (2,-.08) {reference torus \((0,0)\)};
\node at (3.5,.75) {\(R\)};
\end{tikzpicture}
\caption{Transverse rectangle in the boundary collar. The marked points represent tori; the handles attach on the upper two and the new thimble ends on the lower one.}\label{fig:rect}
\end{figure}

The deck map \(\iota\times\mathrm{id}\) fixes the base angle and preserves \(d\). By fixing the two ramification points on \(d\) and interchanging the two lifts of the interior of the branch arc, the involution reverses the orientation of \(d\). It exchanges \(\theta+d\) and \(\theta-d\) with the same relative Euler number. A representative of either slope is isotopic on the torus to the graph of a single traversal of \(d\). Extend the isotopy through a collar to carry the disk and its pushoff. The disks for different choices of slope will be used in separate blocks.
\end{proof}

\section{Disks with prescribed boundary slopes}\label{sec:planar}
In a single block, Proposition~\ref{prop:one} gives disks of framing \(-1\) for the slopes \(\theta\pm a\) and \(\theta\pm b\). The curve \(c\) lifts the arc ending on the negative branch section. Every disk in that block with boundary slope \(\theta\pm c\) has even torus-relative framing.

\begin{theorem}\label{thm:criterion}
Let \(N\ge1\). On \(T=c\times S^1\subset\partial B_N\), a disk of torus-relative framing \(-1\) exists for each of the slopes \(\theta\pm c\) if \(N\) is even. If \(N\) is odd, any properly embedded disk of either slope has even torus-relative framing.
\end{theorem}
\begin{proof}
We begin with \(N=2\), the case \(K^2=16\). The curves \(a,b,c\) cut \(\Sigma\) into two pairs of pants \(Q_+,Q_-\). To see this, remove a disk about each of the three branch arcs downstairs. The complementary pair of pants has trivial double cover, since each boundary encloses two branch points. The removed disks lift to annuli. Extending the two sheets to the cores of these annuli gives \(Q_+\) and \(Q_-\). Orient \(a,b,c\) as boundary components of \(Q_+\).

In the degree-three base change of Section~\ref{sec:models}, the inverse image of the regular cap is a pair of pants \(P\). An orientation-reversing diffeomorphism \(P\to Q_+\), followed by inclusion in \(\Sigma\), defines \(f:P\to\Sigma\), with the outer cuff mapping to \(c\). In the pullback trivialization, \(B_2\) is \(\Sigma\times P\) with a copy of \(A\) attached along each inner cuff.

Write \(\gamma_d\) for the boundary-oriented cuff of \(P\) mapping to \(d\), for \(d=a,b,c\). Over \(\gamma_d\) the graph \(\Gamma_f\) represents \(-d+\gamma_d\), since \(f\) has degree \(-1\) on this cuff. At the outer cuff \(\gamma_c=\theta\) in the boundary marking of \(B_2\); hence the slope is \(\theta-c\). At each inner cuff, attachment to its copy of \(A\) fixes the fiber coordinate and sends \(\gamma_d\) to \(-\theta_A\), where \(\theta_A\) denotes the boundary-oriented base circle of that block. The corresponding unoriented slopes in the two blocks are \(\theta_A+a\) and \(\theta_A+b\). Use the disks \(D_a,D_b\) of Proposition~\ref{prop:one} to cap these two cuffs. A boundary isotopy on either attaching torus identifies representatives of the same slope and carries the torus pushoff with it. Since the caps lie in separate blocks, the capped graph is an embedded disk with boundary on the outer torus.

To compute its framing, choose a positive tangent field \(V_d\) on each curve \(d=a,b,c\) (Figure~\ref{fig:pants}, left). On \(d\times S^1\) the vector \((V_d,0)\) is transverse to the boundary graph. The oriented normal bundle of the graph is identified by
\[
          \nu\Gamma_f \longrightarrow f^*T\Sigma,\qquad
                         [(v,w)]\longmapsto v-df(w).
\]
Under this identification its boundary field is \(V_d\). On \(Q_+\) a quarter-turn takes the tangent field on each boundary component to the outward normal; hence the relative Euler number is \(\chi(Q_+)=-1\). Pullback by the orientation-reversing \(f\) gives \(+1\) on the graph. Flatten \(f\) in the inward collar direction, keeping its boundary values fixed, and straighten the disks in their attaching collars. After the boundary isotopy, \((V_d,0)\) is tangent to the attaching torus and transverse to the common boundary curve. Since the gluing fixes the fiber coordinate, this vector gives the torus pushoff on both sides. The normal sections therefore glue without extra winding. Measured against \((V_c,0)\) on the outer torus, the disk has framing \(1-1-1=-1\). An orientation-preserving map \(P\to Q_+\) would contribute \(-1\) on the graph and give total framing \(-3\) after capping. In the pullback cap marking of \(\partial B_2\), the outer torus is the \(B\)-side torus \(c\times S^1\) in \eqref{eq:factor}. For the slope \(\theta-c\), the framing vector in the torus twist collar is the same field \((V_c,0)\).

\begin{figure}[htbp]
\centering
\begin{tikzpicture}[x=.90cm,y=.78cm,font=\small]
\begin{scope}
  \draw[curvered,thick] (0,0) ellipse (1.85 and 1.14);
  \draw[curvered,thick,->] (0,0) ++(68:1.85 and 1.14) arc (68:103:1.85 and 1.14);
  \foreach \x/\d/\col in {-.77/a/curveblue,.77/b/curvegreen}{
    \draw[\col,fill=\col!5,thick] (\x,-.06) ellipse (.52 and .56);
    \draw[\col,thick,->] (\x,-.06) ++(120:.52 and .56) arc (120:54:.52 and .56);
    \node[\col] at (\x,-.06) {\(D_{\d}\)};
    \node[\col,above,inner sep=1pt] at (\x,.50) {\(V_{\d}\)};
  }
  \node[curvered,above] at (0,1.16) {\(V_c\)};
  \node at (0,-1.52) {cuffs of \(Q_+\)};
\end{scope}
\begin{scope}[xshift=2.9cm]
\foreach \i/\sgn in {0/+,1/-,2/+,3/-,4/+}{
  \node[draw=black!70,fill=white,rounded corners=2pt,inner sep=3pt]
    (pant\i) at (1.42*\i,0) {\(Q_{\sgn}\)};
  \draw[curvegreen,line width=.85pt] (pant\i.south)--(1.42*\i,-.61)
    node[below,text=curvegreen] {\(b\)};
}
\foreach \i/\j/\curve/\col in {0/1/a/curveblue,1/2/c/curvered,2/3/a/curveblue,3/4/c/curvered}{
  \draw[\col,line width=.95pt] (pant\i.east)--node[above,text=\col]{\(\curve\)}(pant\j.west);
}
\draw[curvered,line width=.95pt] (pant0.west)--(-.76,0) node[left] {\(c\)};
\draw[curveblue,line width=.95pt] (pant4.east)--(6.43,0) node[right] {\(a\)};
\node at (2.84,-1.52) {pants in \(P\) for \(m=3\)};
\end{scope}
\end{tikzpicture}
\caption{At left the arrows give the tangent fields in the marked fiber. The disks \(D_a,D_b\) attach in separate blocks. The graph over the outer cuff has slope \(\theta-c\). At right each vertex is a pair of pants, and each internal edge identifies collars mapping to opposite sides of the indicated curve in \(\Sigma\).}\label{fig:pants}
\end{figure}
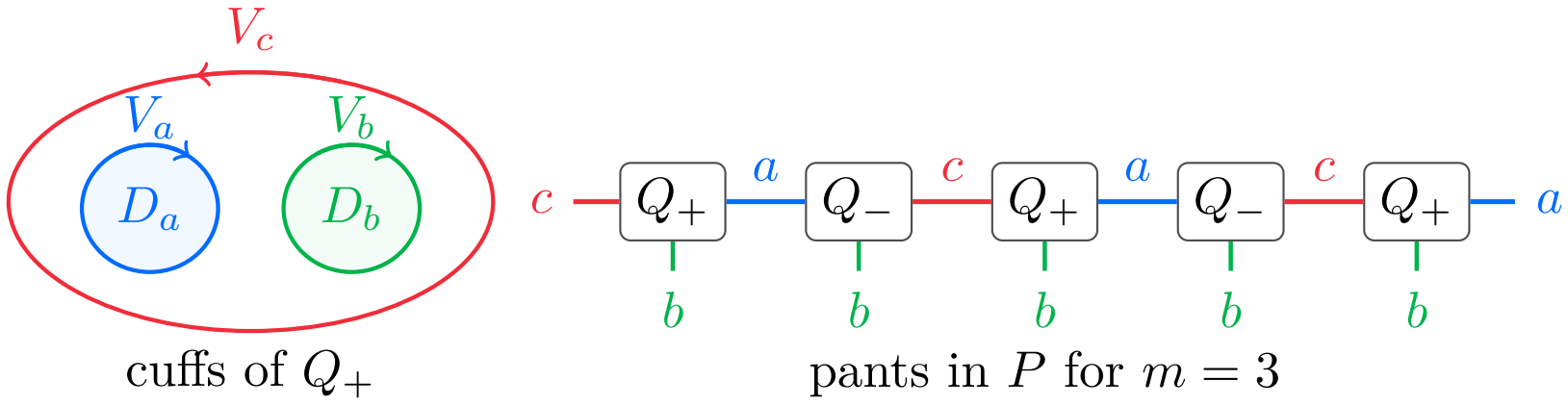

For \(N=2m\), \(m>1\), assemble \(P\) from \(2m-1\) pairs of pants in the order \(Q_+,Q_-,\ldots,Q_+\), orienting each copy oppositely to its target. Join consecutive pants along \(a,c,a,c,\ldots\) by projection to the same target circle (Figure~\ref{fig:pants}, right). The two incident collars map to opposite sides of that circle, giving an orientation-reversing immersion \(f:P\to\Sigma\) after smoothing. The incidence graph is a tree; hence \(P\) has genus zero and \(\chi(P)=1-2m\). The free \(c\)-circle of the first pair of pants is the outer cuff. The inner cuffs consist of the free \(a\)-circle of the last pair of pants and the \(b\)-circle of each of the \(2m-1\) pieces.

Identify \(P\) with the lifted cap of the degree-\((2m+1)\) base change by an orientation-preserving diffeomorphism respecting the outer boundary component. In the pullback trivialization, \(B_{2m}\) is \(\Sigma\times P\) with one copy of \(A\) attached at each inner boundary component. The graph of \(f\) is an embedded surface whose outer boundary has slope \(\theta-c\) in the marking of \(\partial B_{2m}\). At an inner boundary component of degree \(\delta\) over \(d\), reversing the base angle gives slope \(\theta-\delta d\). Thus the block markings give one boundary component of slope \(\theta+a\), \(m\) of slope \(\theta+b\), and \(m-1\) of slope \(\theta-b\), up to orientation of each boundary component. Proposition~\ref{prop:one} supplies their caps.

The two subsurfaces \(Q_+\) and \(Q_-\) inherit the orientation of \(\Sigma\) and have common boundary \(C=a\cup b\cup c\). To compute the relative Euler number of the graph, we use the class
\[
 f_*[P,\partial P]=-m[Q_+,\partial Q_+]-(m-1)[Q_-,\partial Q_-]
                  \quad\text{in }H_2(\Sigma,C;\Z).
\]
Along each cuff of \(Q_+\) or \(Q_-\), the field \(V_d\) is homotopic to the outward normal. Thus \(e(T\Sigma,V)\), with \(V|_d=V_d\), evaluates to \(-1\) on each pair of pants. The contribution from the graph is \(2m-1\).

The sign also follows from \(df\). Before flattening the collars, the differential \(df:TP\to f^*T\Sigma\cong\nu\Gamma_f\) is an orientation-reversing bundle isomorphism. On each cuff mapping to \(d\), the inverse image of \(V_d\circ f\) under \(df\) is a nowhere-zero tangent field, homotopic through nonzero fields to the outward normal of \(P\). The relative Euler number of \(TP\) with this boundary field is \(\chi(P)\). Since \(df\) reverses the plane orientation, the graph contributes \(-\chi(P)=2m-1\). Flattening the collars fixes the boundary map and the vertical pushoff; hence it preserves this relative Euler number.

As in the case \(m=1\), the same vertical field gives the framing on both sides of each gluing circle. The \(2m\) disjoint caps give an embedded disk of framing
\begin{equation}\label{eq:framing}
                 -\chi(P)+2m(-1)=(2m-1)-2m=-1 .
\end{equation}
For all \(m\ge1\) the deck involutions agree with \(\iota\times\mathrm{id}\) on the product. They carry the disk for \(\theta-c\) to a disk of the same framing for \(\theta+c\).

For the parity assertion take any \(N\ge1\). The four classes \([c_1],\ldots,[c_4]\) form an integral basis of \(H_1(\Sigma)\). After orienting the chain in sequence, their intersection matrix is skew-tridiagonal with successive upper-diagonal entries \(1\), and has determinant one. Each of the sixteen assignments of mod-two values on this basis specifies one quadratic refinement of the intersection form. By Johnson's correspondence \cite[Theorem~3A, p.~371]{Johnson}, choose a spin structure on \(\Sigma\) whose refinement satisfies \(q(c_i)=1\) for \(1\le i\le4\). We use the convention that \(q(d)=0\) when the surface framing induces the bounding spin structure on \(d\).

The product spin structure on \(\Sigma\times D^2\) extends over a 2-handle precisely when the spin structure on its attaching circle, in the handle framing, extends across the core disk. For a Lefschetz handle the framing differs from the fiber framing by one turn. This exchanges the two spin structures on the circle; hence the spin structure in the handle framing is bounding precisely when \(q(d)=1\) in the fiber framing. Every vanishing cycle in \(L^N\) satisfies this condition, giving a spin structure on \(B_N\).

Let \(q_T\) be the induced spin quadratic form on the torus, using its normal in \(Y\) and the outward normal of \(Y\) in \(B_N\). Along \(c\) these normals and the fiber framing differ by a constant change of frame. The pants relation gives \([c]=[a]+[b]\) modulo two. Since \(a\) and \(b\) are disjoint and \(q(a)=q(b)=1\), we obtain \(q_T(c)=0\). For a disk bounding a circle on \(T\), its relative framing modulo two equals \(q_T\) of this circle. To see this, compare the bounding spin structure from the disk with the torus pushoff. One turn of the normal vector interchanges the two spin structures on the circle. Choose a nonzero vertical vector tangent to \(c\) at \(p_\infty\). It gives the torus pushoff along \(\{p_\infty\}\times S^1\) and extends as a constant field over the product graph. The \(N\) section caps contribute \(-1\) each, giving relative framing \(-N\) for the section disk in \(B_N\) and consequently \(q_T(\theta)=N\bmod 2\). As \(\theta\cdot c=1\) on \(T\),
\[
                    q_T(\theta\pm c)=N+1\pmod 2 .
\]
Neither unit framing is possible for odd \(N\). For even \(N\), the capped graph gives the required disk and framing in \eqref{eq:framing}.
\end{proof}

For \(K^2=32\), the larger block is \(B_4\). The graph over a five-holed sphere contributes \(3\) and its four caps contribute \(-4\). At \(K^2=24\) the analogous block is \(B_3\), and the parity computation excludes a disk of either unit framing.
\section{The change of gluing}\label{sec:closed}
Give \(T^2=\mathbb R^2/\Z^2\) linear coordinates. If \(T^2\times[-1,1]\) is an oriented torus collar in a three-manifold, a twist \(D_v\) in an integral direction \(v\) is supported in that collar and is given by
\[
   (z,x)\longmapsto (z+\rho(x)v,x),
\]
where the smooth cutoff \(\rho\) is zero near \(-1\), is one near \(1\), and satisfies \(\rho(-x)=1-\rho(x)\). Translations give \(D_vD_w=D_{v+w}\) in the same coordinates. Reversing the collar coordinate \(x\) gives \(D_{-v}=D_v^{-1}\), since translation by \(v\in\Z^2\) is the identity on \(T^2\).

\begin{lemma}\label{lem:extension}
Let \(T\subset\partial W\) be a two-sided torus in the boundary of an oriented four-manifold. Suppose a primitive slope \(\alpha\) on \(T\) bounds a properly embedded disk in \(W\) with \(e_T=-1\). Then \(D_\alpha\) extends to an orientation-preserving diffeomorphism of \(W\).
\end{lemma}
\begin{proof}
The extension and regluing statements are due to Gompf \cite[Theorem~4.1, p.~2881, and Corollary~4.3, p.~2883]{Gompf}. Take a product of \(T\) with a transverse collar rectangle whose outer edge belongs to \(\partial W\), and straighten the disk near its boundary. The disk, truncated at the inner edge, gives a handle with fiber framing minus one by the orientation computation in Lemma~\ref{lem:handles}. A neighborhood \(V\) of the product and handle is the fishtail neighborhood of \cite[Figure~7.2, p.~78]{Akbulut}, a genus-one Lefschetz fibration with one critical point. The handle core is a vanishing thimble with boundary slope \(\alpha\). In the proof of \cite[Lemma~3.1]{AkbulutFishtail}, whose outline he credits to Gompf, Akbulut observes that the twist along a torus fiber of \(\partial V\) in the vanishing direction extends over \(V\).

The boundary of \(V\) is a torus bundle over a circle with monodromy a twist about \(\alpha\). Over an arc \(J\) of that circle the product is the given collar of \(T\) in \(\partial W\).

Cut the boundary bundle outside \(\overline J\). The clutching map is isotopic to its linear action \(M\) on \(H_1(T)\), since the oriented mapping class group of the torus is \(\mathrm{SL}_2(\Z)\). Carry out this change near the cut to keep the product over \(J\). In coordinates \((z,1)\sim(Mz,0)\), we have \(M\alpha=\alpha\) and one can choose \(\beta\in\Z^2\) with \(M\beta=\beta+\alpha\). Extend the twist by the identity over the rest of \(\partial V\). It is translation by \(v(t)=\rho(t)\alpha\), where \(\rho\) rises from zero to one in \(J\). An isotopy to the identity is given by translation by
\[
 v_s(t)=(1-s)v(t)+s\beta,\qquad 0\le s\le1 .
\]
\(v_s(0)-Mv_s(1)=-\alpha\) is integral, and the translations are constant in \(t\) near the endpoints. At \(s=1\) translation by \(\beta\) is the identity. This isotopy \(h_s\) of \(\partial V\) extends over an inward collar by \((y,u)\mapsto(h_{\lambda(u)}(y),u)\), where \(\lambda\) is zero near the boundary and one near the inner end. The collar extension is the identity near the inner end and on a collar of the outward face shared with the complement of \(V\), since \(h_0\) is supported over \(J\) and \(\lambda\) is zero near the boundary. It therefore extends smoothly by the identity over the rest of \(W\). Reversing the collar convention uses the inverse extension.
\end{proof}

\begin{proof}[Proof of the diffeomorphism assertion in Theorem~A]
Set \(B=B_{2m}\). The two closed words of Section~\ref{sec:models} give
\[
 \Xs(r)=A\cup_\psi B,\qquad \Xg(r)\cong A\cup_\phi B .
\]
Use the pullback cap marking on \(\partial B\). Let \(s\) parametrize \(c\) and choose compatible base angles \(\theta_A,\theta\) with the induced boundary orientations. The gluing \(\psi:\partial A\to\partial B\) fixes the fiber coordinate and satisfies \(\psi(s,\theta_A)=(s,-\theta_A)\) on \(T=c\times S^1\). All twists below use this \(B\)-side torus, on which the disk of Theorem~\ref{thm:criterion} has relative framing \(-1\). On each fiber the restriction of \(D_{\varepsilon c}\) to the annulus about \(c=c_5\) is \((s,x)\mapsto(s+\varepsilon\rho(x),x)\), a Dehn twist about \(c_5\) whose sign depends on \(\varepsilon\) and the collar orientation. Choose \(\varepsilon\) such that this restriction represents the twist \(t_5^{-1}\) used in Section~\ref{sec:models}. With the marking on \(B\) fixed, replacing \(\psi\) by \(\phi=D_{\varepsilon c}\psi\) conjugates each monodromy factor of \(A\) by this twist, as in Section~\ref{sec:models}.

On the \(A\) side, the ordinary ramification disk has boundary at \(p_\infty\in c\) with slope \(\theta\) up to sign and framing \(-1\). On the \(B\) side Theorem~\ref{thm:criterion} gives a disk with boundary \(\theta+\varepsilon c\) and framing \(-1\). By Lemma~\ref{lem:extension} choose diffeomorphisms \(e_A\) and \(e_B\) of the two pieces with boundary values \(\psi^{-1}D_\theta\psi\) and \(D_{\theta+\varepsilon c}\), respectively. The sign of the twist changes if the boundary convention reverses its generator. Taking the inverse of the extension realizes the required boundary value. A boundary isotopy can be absorbed in a collar. Their restrictions obey
\begin{equation}\label{eq:factor}
 (e_B|_{\partial B})\,\psi\,(e_A|_{\partial A})^{-1}
       =D_{\theta+\varepsilon c}D_\theta^{-1}\psi
       =D_{\varepsilon c}\psi=\phi .
\end{equation}
In the \(B\)-side coordinates, \(D_{\theta+\varepsilon c}\) and \(D_\theta\) both add \(\rho(x)\) to the base angle. In \(D_{\theta+\varepsilon c}D_\theta^{-1}\) these changes cancel, leaving the twist about \(c\) on each fiber. The maps \(e_A\) and \(e_B\) therefore glue to an orientation-preserving diffeomorphism \(G:A\cup_\psi B\to A\cup_\phi B\). The fibration isomorphism \(h:A\cup_\phi B\to\Xg(r)\) of Section~\ref{sec:models} carries a fiber in the reglued common boundary to a regular ruling fiber and sends \(c\times S^1\) to the rim torus \(T\). The composite \(\Phi=h\circ G:\Xs(r)\to\Xg(r)\) gives the required diffeomorphism.

\end{proof}

The deck involutions cannot be intertwined by a homeomorphism of the two closed covers. The special cover has two connected components in its fixed set, over the negative section and the connected finite branch curve. In the general cover the smooth branch divisor is ample and hence connected; hence the fixed set has one component. The involution in Sections~\ref{sec:handles} and~\ref{sec:planar} acts on the individual summands.

\section{The fiber and the rim torus}\label{sec:fiber}
The gluing map identifies \(Y_A=\partial A\) with \(Y_B=\partial B\). Under the inclusion \(j:Y_B\hookrightarrow A\cup_\phi B\cong\Xg(r)\), the torus \(c\times S^1\) maps to the rim torus \(T\), and a fiber of \(Y_B\) maps to a regular fiber of the closed fibration.

\begin{proposition}\label{prop:rim}
In the \(B\)-side marking, the composite \(\Phi=h\circ G\) of Section~\ref{sec:closed} satisfies
\[
          \Phi_*[F_{\rm sp}]=[F_{\rm gen}]\pm[T].
\]
The homomorphism \(j_*:H_2(Y_B;R)\to H_2(\Xg(r);R)\) is injective for \(R=\Z\) and for \(R=\mathbb F_p\) at every prime \(p\). The integral class of \(T\) is primitive.
\end{proposition}
\begin{figure}[htbp]
\centering
\begin{tikzpicture}[x=1cm,y=1cm,font=\small,line cap=round,line join=round]
  \begin{scope}
    \node at (0,1.42) {Annulus in the marked fiber};
    \fill[black!5,even odd rule] (0,0) ellipse (1.60 and .93)
                                  (0,0) ellipse (.62 and .36);
    \draw[black!55] (0,0) ellipse (1.60 and .93);
    \draw[black!55] (0,0) ellipse (.62 and .36);
    \draw[curvered,line width=1pt] (0,0) ellipse (1.11 and .65);
    \node[curvered,fill=white,inner sep=1.4pt] at (-.72,-.50) {\(c\)};
    \draw[curvegreen,->,>=stealth,line width=1.1pt] (.62,0)--(1.60,0);
    \fill[curvegreen] (1.11,0) circle[radius=1.5pt];
    \node[above right,text=curvegreen,inner sep=2pt] at (1.55,.035) {\(\eta\)};
  \end{scope}
  \begin{scope}[shift={(4.25,0)}]
    \node at (2.25,1.42) {Lift of the angle along \(\eta\)};
    \draw[black!55,densely dashed] (0,-.71)--(4.50,-.71);
    \draw[black!55,densely dashed] (0,.84)--(4.50,.84);
    \node[left] at (0,-.71) {\(\theta_0\)};
    \node[left] at (0,.84) {\(\theta_0+1\)};
    \draw[black!40,line width=.45pt] (0,-.80)--(0,.90) (4.50,-.80)--(4.50,.90);
    \draw[curveblue,line width=1.3pt] (0,-.71)--(.55,-.71)
      .. controls (1.87,-.71) and (2.63,.84) .. (3.95,.84)--(4.50,.84);
    \node[below] at (0,-.81) {\(-1\)};
    \node[below] at (4.50,-.81) {\(1\)};
    \node[below] at (2.25,-.81) {\(x\)};
  \end{scope}
\end{tikzpicture}
\caption{Image of a fiber in the \(B\)-side collar. The angular coordinate winds once along \(\eta\); the dashed levels represent the same angle. Its product with \(c\) gives the rim torus \(T\).}\label{fig:rim-collar}
\end{figure}
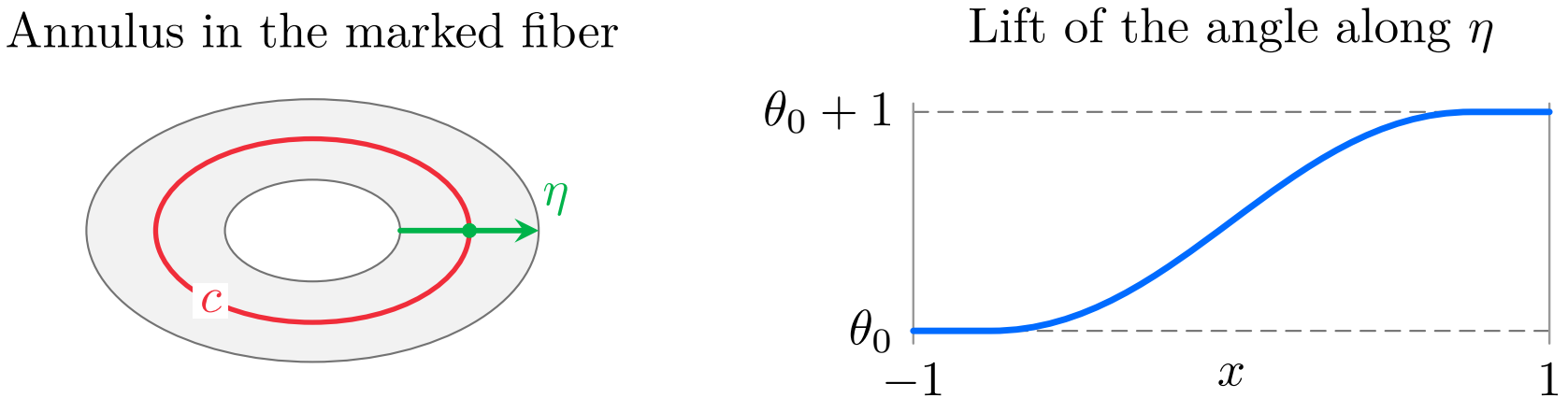
\begin{proof}
On \(\partial B\), the map \(G\) agrees with \(D_{\theta+\varepsilon c}\). Hence, on the annulus, the image of the fiber at angle \(\theta_0\) is parametrized by
\[
             (s,x)\longmapsto
              (s+\varepsilon\rho(x),\,x,\,\theta_0+\rho(x)).
\]
Outside the annulus it is the original fiber. Its projection to \(\Sigma\) is the annular Dehn twist extended by the identity, hence an orientation-preserving diffeomorphism. After reparametrizing that projection, the last coordinate gives a map \(g:\Sigma\to S^1\) constant off the annulus and winding once along a transverse arc \(\eta\) across the annulus (Figure~\ref{fig:rim-collar}). Therefore \(g^*[d\theta]=\pm\PD_\Sigma[c]\), where \(d\theta\) has period one. The Künneth decomposition of \(H_2(\Sigma\times S^1;\Z)\) gives the graph class
\[
             [\Sigma\times\{\theta_0\}]\pm[c\times S^1].
\]
Equivalently, pairing the graph with \(\lambda\smile[d\theta]\) gives \(\pm\langle\lambda,[c]\rangle\) for each \(\lambda\in H^1(\Sigma;\Z)\). Applying \(j_*\) gives \(\Phi_*[F_{\rm sp}]=[F_{\rm gen}]\pm[T]\).

For \(W=A,B\), the handle description begins with \(\Sigma\times D^2\) and attaches 2-handles along vanishing curves. The four chain curves occur as vanishing cycles, and their union is a spine of a genus-two surface with one disk removed. Indeed, a regular neighborhood of the chain double covers a disk containing the first five branch points, and its complement double covers a disk branched once. The circles therefore normally generate \(\pi_1(\Sigma)\). Van Kampen gives \(\pi_1(W)=1\), and hence \(H_1(W;\Z)=0\). Poincaré--Lefschetz duality gives \(H_3(W,\partial W;R)=H^1(W;R)=0\) with either choice of coefficients. The exact sequence of the pair injects \(H_2(\partial W;R)\) into \(H_2(W;R)\). To pass to the closed manifold, suppose that \(y\in H_2(Y_A;R)\) maps to zero there. By Mayer--Vietoris there exists \(z\in H_2(Y_A;R)\) with
\[
                   (i_{A*}y,0)
                  =(i_{A*}z,-i_{B*}\phi_*z).
\]
Injectivity on the \(B\) side gives \(z=0\) and injectivity on the \(A\) side then gives \(y=0\). Identifying the boundaries by \(\phi\) proves the same assertion for \(Y_B\). The rim torus class \([c\times S^1]\) survives modulo every prime.

For an integral dual to \([T]\), choose an oriented loop \(\gamma\) in a fiber of the common boundary meeting \(c\) transversely once. Insert a collar \(Y_B\times[-1,1]\) between the pieces, using \(\phi\) to mark its \(A\)-end. The two end loops of \(\gamma\times[-1,1]\) bound integral 2-chains in the respective pieces since their first homology vanishes. Cap the cylinder with these chains, with compatible orientations. The resulting cycle meets \(T\subset Y_B\times\{0\}\) once with sign, entirely in the cylinder. Its pairing with \([T]\) is \(\pm1\), proving primitivity and infinite order.
\end{proof}

\begin{proposition}\label{prop:characteristic}
For odd \(r\ge3\), \(F_{\rm sp}\) is characteristic and \(F_{\rm gen}\) is noncharacteristic. In particular no homeomorphism of the two surfaces can identify the two displayed fiber classes, even modulo two.
\end{proposition}
\begin{proof}
An oriented surface in an oriented four-manifold is characteristic if its mod-two Poincaré dual is \(w_2\). On a complex surface \(w_2\) is the reduction of the canonical class. The pullback of the negative section is twice the ramification divisor. Consequently \eqref{eq:canonical} yields
\[
      K_{\Xs}=2\PD[R_\infty]+(3r-2)\PD[F_{\rm sp}].
\]
For odd \(r\) this reduces to \(\PD[F_{\rm sp}]\).

On \(\Xg(r)\) remove a regular fiber neighborhood. The resulting fibration over the disk has word \(W_0^{2r}\); hence every \(c_i\), \(1\le i\le5\), occurs as a vanishing curve. A spin structure on this complement would restrict on a regular fiber to a quadratic refinement \(q\) with \(q(c_i)=1\) for every \(i\), by the same handle extension condition as in Theorem~\ref{thm:criterion}. Since \(c_1,c_3,c_5\) bound the pair of pants \(Q_+\) of Section~\ref{sec:planar}, we have \([c_5]=[c_1]+[c_3]\) modulo two. As \(c_1\cdot c_3=0\), it would follow that \(q(c_5)=0\). Thus \(w_2\) restricts nontrivially to the complement, whereas the dual of the missing fiber restricts to zero. This proves the distinction independently of \(\Phi\). Its invariance under homeomorphism follows from the characterization of \(w_2\) by the mod-two intersection form.
\end{proof}

Naturality of \(w_2\) and Proposition~\ref{prop:rim} identify the characteristic class on the general surface as \(\PD([F_{\rm gen}]+[T])\) modulo two. 

\section{The canonical symplectic forms}\label{sec:symplectic}
Both canonical bundles are ample. On each surface \(X_i\) choose a K\"ahler form \(\omega_i\) with \([\omega_i]=c_1(\mathcal K_{X_i})_{\mathbb R}\), where \(\mathcal K_{X_i}\) denotes the holomorphic canonical bundle and \(i\in\{\mathrm{sp},\mathrm{gen}\}\). On either fixed complex surface the segment between any two such K\"ahler forms consists of cohomologous K\"ahler forms; hence Moser's theorem identifies them by an isotopy. Catanese proved more generally that the canonical symplectic structure of a minimal surface of general type is invariant under smooth deformation of the complex surface \cite{Catanese}.

\begin{proposition}\label{prop:canonical}
The diffeomorphism of Theorem~A satisfies \(\Phi^*K_{\Xg}=K_{\Xs}\) in integral cohomology. In particular \(\Phi^*\omega_{\rm gen}\) and \(\omega_{\rm sp}\) represent the same real cohomology class.
\end{proposition}
\begin{proof}
On the product boundary \(Y=\Sigma\times S^1\) consider the complex tangent sequence of the holomorphic ruling on the target, transported by the fibration isomorphism of Section~\ref{sec:models}. The vertical tangent bundle is the oriented bundle \(\operatorname{pr}_\Sigma^*T\Sigma\). The tangent line from the base is trivial since it pulls back from a circle. Along \(T=c\times S^1\), a nowhere-zero tangent field on \(c\) gives a nowhere-zero section of the vertical tangent bundle. Hence \(K_{\Xg}\cdot[T]=0\). Adjunction on each square-zero genus-two fiber gives \(K_{\Xs}\cdot[F_{\rm sp}]=K_{\Xg}\cdot[F_{\rm gen}]=2\).

For a minimal K\"ahler surface of general type with \(p_g>0\), the unordered pair of canonical classes \(\{K,-K\}\) is a smooth invariant \cite{FM}, \cite[Theorem~1, p.~104]{Brussee}. Both surfaces here satisfy these hypotheses. Evaluating \(\Phi^*K_{\Xg}\) on \([F_{\rm sp}]\) and using Proposition~\ref{prop:rim} gives \(2\), which selects \(+K_{\Xs}\).
\end{proof}

Identify divisor classes with their Poincar\'e duals in homology, and put \(G=\Phi_*[F_{\rm sp}]\) and \(D=\Phi_*[R_\infty]\). On the general surface, \(H'\) denotes the pullback of the square-zero section \(H\) on \(\F_0\). Proposition~\ref{prop:canonical} and the special-side formula in the proof of Proposition~\ref{prop:characteristic} give the integral identity
\[
                  2D=K_{\Xg}-(3r-2)G.
\]
The class \(D\) is represented by a smoothly embedded sphere of square \(-r\), since \(2R_\infty=\pi_{\rm sp}^*S\) and \(S^2=-2r\). We have \(K_{\Xg}\cdot D=r-2\) by adjunction on the source. The boundary classes \([F_{\rm gen}]\) and \([T]\) pair trivially, as one may push either into a parallel copy of the common boundary. Hence \([F_{\rm gen}]\cdot D=1\), and \eqref{eq:canonical} gives \(H'\cdot D=(r-2)-(2r-2)=-r\). In the first pair these three pairings are \(1,1,-3\). The divisor class \(H'\) is nef; hence \(D\) has no effective representative for the chosen general complex structure.

Consider a model collar with coordinates \((s,x,\theta,u)\), boundary \(u=0\), and split symplectic form \(\Omega=dx\wedge ds+du\wedge d\theta\). For a slope \(pc+q\theta\), the map
\[
 (s,x,\theta,u)\longmapsto
 \bigl(s+p\rho(x)+qu\rho'(x),\,x,\,\theta+q\rho(x),\,u\bigr)
\]
extends the boundary twist \(D_{pc+q\theta}\) over this collar and preserves \(\Omega\). Indeed, in the pullback of \(\Omega\) the two additional terms are \(q\rho'(x)\,dx\wedge du\) and \(q\rho'(x)\,du\wedge dx\), which cancel.

Each regular torus fiber in the auxiliary genus-one neighborhood of Lemma~\ref{lem:extension} is homologous there to its boundary torus. Under the identification with the target, this torus is \(T\). Proposition~\ref{prop:canonical} gives \(\int_T\omega_{\rm gen}=0\). For \(T\) to be Lagrangian for \(\omega_{\rm gen}\), the restriction of \(\omega_{\rm gen}\) to \(T\) would have to vanish pointwise. Every regular torus fiber also has area zero for any form in the canonical class; hence none can be symplectic for such a form. This argument does not give a symplectic extension of the twist for the canonical forms. The existence of a canonical symplectomorphism for every pair with \(K^2=16m\), \(m\geq 1\), is established in \cite{AAKCanonical}; whether the particular diffeomorphism constructed here is isotopic to a symplectomorphism is a separate question.

The isotopy class of \(\Phi\) contains a symplectomorphism precisely when \(\omega_{\rm sp}\) and \(\Phi^*\omega_{\rm gen}\) can be joined by a smooth path of symplectic forms in their common cohomology class. Along such a path \(\omega_t\), the derivative \(\dot\omega_t\) has a primitive \(\eta_t\) depending smoothly on \(t\). The flow \(h_t\) of the vector field determined by \(\iota_{V_t}\omega_t=-\eta_t\) satisfies \(h_1^*\Phi^*\omega_{\rm gen}=\omega_{\rm sp}\). Conversely, an isotopy from \(\Phi\) to a symplectomorphism yields such a path by pullback. For the first pair, the Donaldson--Gompf criterion, stated by Auroux \cite[Corollary~2.5, p.~2179]{AurouxPencils}, says that the canonical forms are symplectomorphic precisely when, for some \(k\ge1\), the generic \(|kK|\)-pencils have equivalent factorizations up to Hurwitz moves and global conjugation. The fiber has one boundary component for each base point of the pencil. In the mapping class group fixing the boundary pointwise, the monodromy factors multiply to the boundary multitwist. The genus-two monodromy relation in Section~\ref{sec:closed} does not by itself imply equivalence of the canonical pencils.

\subsection*{The genus-seventeen canonical pencils}
Suppose \(K^2=16\). Let \(S=\Sigma_{17,16}\) be the fiber of a canonical pencil with a disk removed at each base point, and let \(\Gamma=\Mod(S,\partial S)\). In this subsection we use Auroux's left-to-right convention for products of mapping classes \cite[Remark~3.3]{AurouxPencils}. For a tuple \(U\), let \(\Pi U\) denote its ordered product and \({}^{g}U\) the tuple obtained by conjugating each entry by \(g\). Successive Hurwitz moves give the two block interchanges
\begin{equation}\label{eq:pencil-interchange}
   (U,V)\sim({}^{\Pi U}V,U),\qquad
   (U,V)\sim(V,{}^{(\Pi V)^{-1}}U).
\end{equation}
Here \(\sim\) denotes Hurwitz equivalence, before any global conjugation.

In Auroux's description the special and general pencils have representatives \((A_0,B_0)\) and \(({}^\phi A_0,B_0)\), where \(A_0\) has 64 entries and \(B_0\) has 132. The marked fiber is a double cover of a sphere with eight disks removed. The 36 branch points are \(\alpha,\widetilde\alpha_j,\widetilde q_{i,j}\), where \(1\le j\le5\) and \(1\le i\le6\). The twist \(\phi\) is about the lift of the segment from \(\alpha\) to \(\widetilde\alpha_5\). The special factorization consists of six consecutive tuples \(W_i\) followed by \(\delta_7^+,\delta_7^-,\delta_8^+,\delta_8^-\), where
\[
\begin{aligned}
 H&=(\bar\tau_1,\bar\tau_2,\bar\tau_3,\bar\tau_4)^5,\\
 W_i&=(\zeta_{i,1},\ldots,\zeta_{i,5},\xi_{i,1},\ldots,\xi_{i,5},
                  \delta_i^+,\delta_i^-,H).
\end{aligned}
\]
Powers of a tuple denote concatenation. Here \(A_0=(W_1,W_2)\). The twists \(\bar\tau_j\) lift the half-twists between consecutive \(\widetilde\alpha_j,\widetilde\alpha_{j+1}\). The arcs for \(\zeta_{i,j}\) join \(\widetilde\alpha_j\) to \(\widetilde q_{i,j}\) in the upper half-plane. The twists \(\delta_i^\pm\) are about the two lifts of a loop enclosing \(\alpha\), all five \(\widetilde\alpha_j\), and the \(i\)-th deleted disk. These are the cycles of \cite[Figure~8 and Theorems~3.2, 4.4, 5.1]{AurouxPencils}.

\begin{proposition}\label{prop:pencil-tail}
The two canonical pencils admit factorizations \((A,B)\) and \(({}^\phi A,B)\) in \(\Gamma\), with \(20\) entries in \(A\) and \(176\) in \(B\). The entries of \(B\) generate a subgroup containing \(\phi\).
\end{proposition}
\begin{proof}
We first change the paths within \(W_i\) for \(i=1,2\). Set \(s=\bar\tau_4\) and \(x=\zeta_{i,5}\). The product \(\Pi W_i\) commutes with \(s\). Indeed, in the quotient sphere the disk containing \(\alpha\) and the five \(\widetilde\alpha_j\) travels once around the five \(\widetilde q_{i,j}\) and the \(i\)-th deleted disk, preserving the arc from \(\widetilde\alpha_5\) to \(\widetilde\alpha_4\) inside the moving disk \cite[\S3.3]{AurouxPencils}. Either lift preserves its vanishing circle. Write \(W_i=(P,s)\). Since \(\Pi W_i=(\Pi P)s\) commutes with \(s\); the same is true of \(\Pi P\). Thus \eqref{eq:pencil-interchange} gives \((P,s)\sim({}^{\Pi P}s,P)=(s,P)\). The five upper arcs for \(\zeta_{i,j}\) are disjoint because the order of their starting points is opposite to that of their endpoints. We may therefore place \(x\) immediately after \(s\).

Apply \((s,x)\sim(sxs^{-1},s)\). In Auroux's left-to-right convention, the supporting arc of \(sxs^{-1}\) is the image of the arc for \(x\) under the inverse half-twist. Choose a small disk downstairs containing \(\widetilde\alpha_5,\widetilde\alpha_4\) and no other branch point or deleted disk. The inverse half-twist supported in this disk lifts to the Dehn twist \(s^{-1}\) on its annular preimage. In oriented coordinates put these two points at \(-1,1\). The segment from \(\alpha\) to \(\widetilde\alpha_5\) meets the disk along the negative real ray up to \(-1\). Represent the upper arc for \(x\) such that its initial portion leaves \(-1\) through the upper-left quadrant, with radius increasing to the boundary of the disk. This choice is local and leaves the original arc fixed outside the disk. In particular, for \(i=2\) its passage above the preceding \(\widetilde q_{1,j}\) and \(z_1\) is unchanged.

On the disk take the inverse half-twist to be the clockwise rotation by \(\pi\) on a smaller concentric disk containing the two points, tapered to zero near the boundary. An interior point of the initial portion has argument in \((\pi/2,\pi)\) before the twist. Subtracting the rotation angle, which lies in \([0,\pi]\), leaves its argument in \((-\pi/2,\pi)\). Thus the new arc starts at \(\widetilde\alpha_4\) and avoids the negative real segment supporting \(\phi\). Its lift and the lifts of the four upper arcs for \(j=1,\ldots,4\) are disjoint from the vanishing circle of \(\phi\).

In each of the two tuples this gives five upper-arc twists commuting with \(\phi\). The two twists \(\delta_i^\pm\) also commute with \(\phi\), since their defining loop encloses its supporting segment. The fifteen occurrences of \(\bar\tau_1,\bar\tau_2,\bar\tau_3\) are disjoint from that segment as well. We move these \(5+2+15=22\) entries from each tuple to the end of \(A_0\), taking the selected entries from right to left and sliding each to the right across the intervening unselected entries by the first move in \eqref{eq:pencil-interchange}, stopping just before the previously collected entries. Each selected twist retains its value. Hurwitz moves commute with entrywise conjugation; hence the same moves on the general side give the same 44 final entries and the \(\phi\)-conjugates of the remaining 20.

The enlarged common tuple \(B\) still contains \(W_3,\ldots,W_6\), hence all four \(\bar\tau_j\). The subgroup generated by the entries of \(B\) contains \(x\) for \(i=1,2\), since it contains both \(s\) and \(sxs^{-1}\). It therefore contains all the \(\zeta_{i,j}\) and all eight pairs \(\delta_i^\pm\). The \(\zeta_{i,j}\) and \(\bar\tau_j\) generate the lifted braid group on the 35 points other than \(\alpha\). Auroux obtains \(\phi\) from that group and the eight pairs of lifts by successive conjugations \cite[Lemmas~6.2, 6.4, 6.5 and proof of Proposition~6.1]{AurouxPencils}. Thus the subgroup generated by the entries of \(B\) contains \(\phi\).
\end{proof}

\begin{proposition}\label{prop:pencil-quotient}
Let \(C\) be the boundary of the genus-two subsurface of \(S\) carrying the four twists \(\bar\tau_1,\ldots,\bar\tau_4\). The images of the two canonical factorizations are Hurwitz equivalent in \(\Gamma/\langle\!\langle t_C\rangle\!\rangle\), the quotient by the normal subgroup generated by \(t_C\). For a base point \(*\in\partial S\), set \(\pi=\pi_1(S,*)\). The ordered actions are Hurwitz equivalent both on \(H_1(S;\Z)\) and on the two-step nilpotent quotient \(\pi/[\pi,[\pi,\pi]]\).
\end{proposition}
\begin{proof}
The disk containing just the five \(\widetilde\alpha_j\) lifts to a genus-two surface with one boundary circle \(C\). The four-chain relation gives \((\Pi H)^2=t_C\), as in Section~\ref{sec:models}. Starting with Auroux's tuples, collect the copies of \(H\) in \(W_3,W_4\) into a single tuple \(E=(H,H)\), just after \(A_0\). To move a copy of \(H\) to the left past a block \(P\), use the interchange
\[
 (P,H)\sim\bigl(H,{}^{(\Pi H)^{-1}}P\bigr).
\]
In both factorizations, apply this move first to the copy of \(H\) in \(W_3\), then to the copy in \(W_4\), placing the second immediately after the first. The copies of \(H\) in \(W_5,W_6\) still contain every \(\bar\tau_j\). Upon deletion of \(E\), the remaining subgroup therefore contains the deleted entries as well as the entries in their original, unconjugated form. The monodromy subgroup is therefore unchanged on either side. Auroux proves that these subgroups coincide in \(\Gamma\) and contain \(\phi\) \cite[Proposition~6.1, p.~2206]{AurouxPencils}.

In the stated quotient \(\Pi E=1\). For a single factor \(x\), two successive applications of the first interchange in \eqref{eq:pencil-interchange} give
\[
                    (E,x)\sim(x,E)\sim({}^{x}E,x).
\]
The inverse moves conjugate \(E\) by \(x^{-1}\). Since \(E\) and its conjugates have product one, each can cross an intervening factor in either direction without altering the entries of the block or the value of that factor. We may thus move \(E\) just before any chosen factor, perform the two moves, and return the conjugated block to its original position. Repetition realizes conjugation by any word in the remaining factors and leaves those factors in place.

The first entry of \(E\) is \(\bar\tau_1\). Consecutive twists in the four-chain satisfy the braid relation; hence they are conjugate in the subgroup they generate. The curves for \(\bar\tau_4\) and \(\phi\) meet once and give the same braid relation. Thus some element \(g\) of the common remaining subgroup conjugates \(\bar\tau_1\) to \(\phi\). Replace \(E\) by \({}^g E\) using the preceding interchanges. Its first factor is now \(\phi\), immediately after \(A_0\).

The products \(\Pi A_0\) and \(\phi\) commute, since both pencil factorizations have the same product and the same final tuple \(B_0\). Hence
\[
             (A_0,\phi)\sim(\phi,A_0)\sim({}^\phi A_0,\phi).
\]
The entries outside \({}^g E\) now agree, in order, with those of the second factorization after \(E\) has been collected and deleted. As shown above, these entries generate the common monodromy subgroup, which contains \(g^{-1}\). Conjugating the whole of \({}^g E\) back by \(g^{-1}\) and reversing the interchanges that collected the two copies of \(H\) gives the second ordered factorization.

For the two representations in the statement, take the base point outside the genus-two subsurface. Its boundary \(C\) is nullhomologous and its based boundary word in \(\pi\) is a product of two commutators, up to conjugacy and orientation. The twist \(t_C\) fixes generators on the exterior and conjugates the four interior handle generators by this word or its inverse. The word is central in \(\pi/[\pi,[\pi,\pi]]\). Both actions therefore factor through the stated quotient.
\end{proof}

To obtain Hurwitz equivalence in the full group \(\Gamma\), it would suffice to realize \(\phi\) as a factor of the common tuple \(B\) of Proposition~\ref{prop:pencil-tail} by Hurwitz moves within \(B\). Further moves would then bring this factor to the front of \(B\) on both sides. The products \(\Pi A\) and \(\phi\) commute by the same cancellation as above. Sliding \(\phi\) across \(A\) and back would then identify the complete factorizations and give a canonical symplectomorphism by \cite[Corollary~2.5, p.~2179]{AurouxPencils}. Whether \(\phi\) occurs as a vanishing twist for such a choice of paths in \(B\) remains open.

\section{Symplectic configurations on the first Horikawa pair}\label{sec:winding}
We specialize to the first pair, \(r=3\). On the general surface \(X=\Xg(3)\), we use \(F=[F_{\rm gen}]\) for the fiber class and \(\kappa=\PD^{-1}K_X\) for the homology class dual to the canonical class. On \(\Xs(3)\) the ramification sphere \(R=R_\infty\) meets each regular genus-two fiber \(P\) once, and
\[
                  \PD^{-1}K_{\Xs}=2[R]+7[P].
\]
We construct the surfaces of Theorem~B by moving \(R\) and \(P\) off the Lagrangian torus in Auroux's surgery. After surgery, the formulas for the fiber class and the canonical class each acquire an undetermined multiple of the core class. These two integer coefficients determine how to wind the annuli.

\subsection*{Surfaces in the surgery exterior and winding of annuli}
Over a loop \(\gamma\) of regular values, Auroux joins the negative branch section to the five-section by an arc in each ruling fiber. The resulting annulus lifts to the surgery torus \(T_0\) in \(\Xs(3)\) \cite[\S4.1]{AurouxPencils}.

\begin{lemma}
In Auroux's surgery model the branched-cover form may be chosen such that \(T_0\) is Lagrangian and both \(R\) and \(P\) are symplectic.
\end{lemma}
\begin{proof}
Let \(\pi:\Xs(3)\to\F_6\) be the double cover, and take \(P\) over a point of \(\gamma\). Use the base form \(\beta\) of Auroux's construction, with the annulus Lagrangian. We take \([\beta]=\PD(\Delta_0+f)\), where \(\Delta_0\) is the positive section of \(\F_6\) and \(f\) is a ruling fiber \cite[Proposition~4.1]{AurouxPencils}. Its pullback is the canonical class of the double cover by \eqref{eq:canonical}. The initial K\"ahler form is positive on the branch curve and the chosen ruling fiber, and by compactness the small perturbation in \cite[\S\S2.4, 4.1]{AurouxPencils} preserves positivity on both. For the lift of this annulus, the branched-cover construction of \cite[\S3]{ADK} gives an exact two-form \(\alpha\) positive on the oriented kernel of \(d\pi\) along the ramification divisor, chosen such that \(T_0\) is Lagrangian for \(\omega_\epsilon=\pi^*\beta+\epsilon\alpha\). For all sufficiently small \(\epsilon>0\) this is a symplectic form in the canonical class used in \cite[Theorem~4.3]{AurouxPencils}.

On \(R\), the restriction of \(\pi^*\beta\) is positive, since \(\pi\) maps \(R\) diffeomorphically to the negative branch section. On \(P\), the restriction is nonnegative and is positive away from its six ramification points: the restriction of \(\pi\) to \(P\) is an orientation-preserving branched cover of the ruling fiber. At each ramification point \(p\in P\), the branch curve is transverse to the ruling fiber; hence \(T_pP=\ker d\pi_p\) with its branched-cover orientation. Thus \(\alpha|_P\) is positive on a neighborhood of each such point. On the compact remainder of \(P\), and on \(R\), positivity persists for sufficiently small \(\epsilon\). This proves the assertion for the same perturbation that keeps \(T_0\) Lagrangian.
\end{proof}

The circles \(R\cap T_0\) and \(P\cap T_0\) are respectively a section and a fiber of the projection \(T_0\to\gamma\). They meet once, at \(R\cap P\). Each surface meets \(T_0\) cleanly along its circle, as one sees at a branch endpoint in the normal coordinate \(w\mapsto w^2\). Let \(M\) be the complement of the interior of a small tubular neighborhood of \(T_0\). The Luttinger gluing preserves the symplectic form on \(M\), changes the meridian, and fixes both longitude classes \cite[Definition~2.1 and the paragraph following it]{ADK}. The surgery gives the cover branched along the braided curve \cite[Proposition~3.1]{ADK}. Auroux identifies it symplectically with \(X\) by lifting a symplectomorphism of the ruled bases \cite[Proposition~4.1 and Theorem~4.3, pp.~2197--2198]{AurouxPencils}. An untouched ruling fiber has area one. On \(\F_0\) this distinguishes its class from the other positive primitive square-zero ruling class, which has area four. Since the untouched ruling fiber is transverse to the branch curve, its full inverse image has Poincar\'e dual equal to the pullback of the dual of the ruling fiber. Under the lifted identification, this inverse image represents \(F\). Fix this identification throughout. Since the gluing fixes both longitudes, it preserves their product in the homology of the boundary three-torus. In the filling \(T^2\times D^2\) this product is represented by \(T^2\times\{z\}\) for \(z\in\partial D^2\), which is homologous to the core. Thus a parallel longitude torus in \(M\) represents the new core class \(\tau\) up to orientation.

Take cotangent coordinates \((s,\theta,x,u)\) near \(T_0\), with \(s,\theta\in\mathbb R/\Z\) and form \(dx\wedge ds+du\wedge d\theta\). Choose the coordinates on the zero section such that the two circles are \(s=0\) and \(\theta=0\), respectively. Since \(R\) is symplectic, pairing its transverse tangent with \(\partial_\theta\) shows that \((u,\theta)\) are coordinates on \(R\) near its circle. Similarly, \((x,s)\) are coordinates on \(P\) near its circle. In these coordinates \(R\) and \(P\) have the respective parametrizations
\[
 (a(\theta,u),\theta,b(\theta,u),u),\qquad
 (s,d(s,x),x,e(s,x)).
\]
The graph functions vanish on the respective circles. Multiply \(a,b\) by a cutoff \(\chi_R(u/\delta)\) which vanishes near zero and equals one for \(|u|\ge\delta\), and multiply \(d,e\) by the corresponding cutoff \(\chi_P(x/\delta)\). Take both cutoffs in \([0,1]\). On the first graph the resulting \(\theta\)-derivatives are \(O(\delta)\) on the modified strip and the \(u\)-derivatives remain bounded. Its area form there is \((1+O(\delta))\,du\wedge d\theta\). The same estimate with \(x,s\) holds on the second graph.

These straightenings preserve the single intersection. The ramification section \(R\) and the fiber \(P\) meet transversely as complex curves, and the chosen symplectic form induces their complex orientations. At the original intersection the two positive tangent frames have determinant \(1-b_u(0,0)e_x(0,0)>0\) in the symplectic orientation. At any additional intersection with \(xu\ne0\) the normal-coordinate equations would give
\[
        1=\chi_R\chi_P\,\frac{b(\theta,u)}{u}\,\frac{e(s,x)}{x}.
\]
The product of the two quotients extends continuously to the origin with value \(b_u(0,0)e_x(0,0)<1\), and is therefore strictly less than one in a sufficiently small neighborhood of the origin. If \(x u=0\), both normal coordinates vanish, and the two circles have just their original intersection. Uniform convergence of the modified surfaces to \(R,P\) as \(\delta\to0\) excludes intersections outside that neighborhood. Thus on a smaller normal disk we may use the cylinders \(s=x=0\) and \(\theta=u=0\).

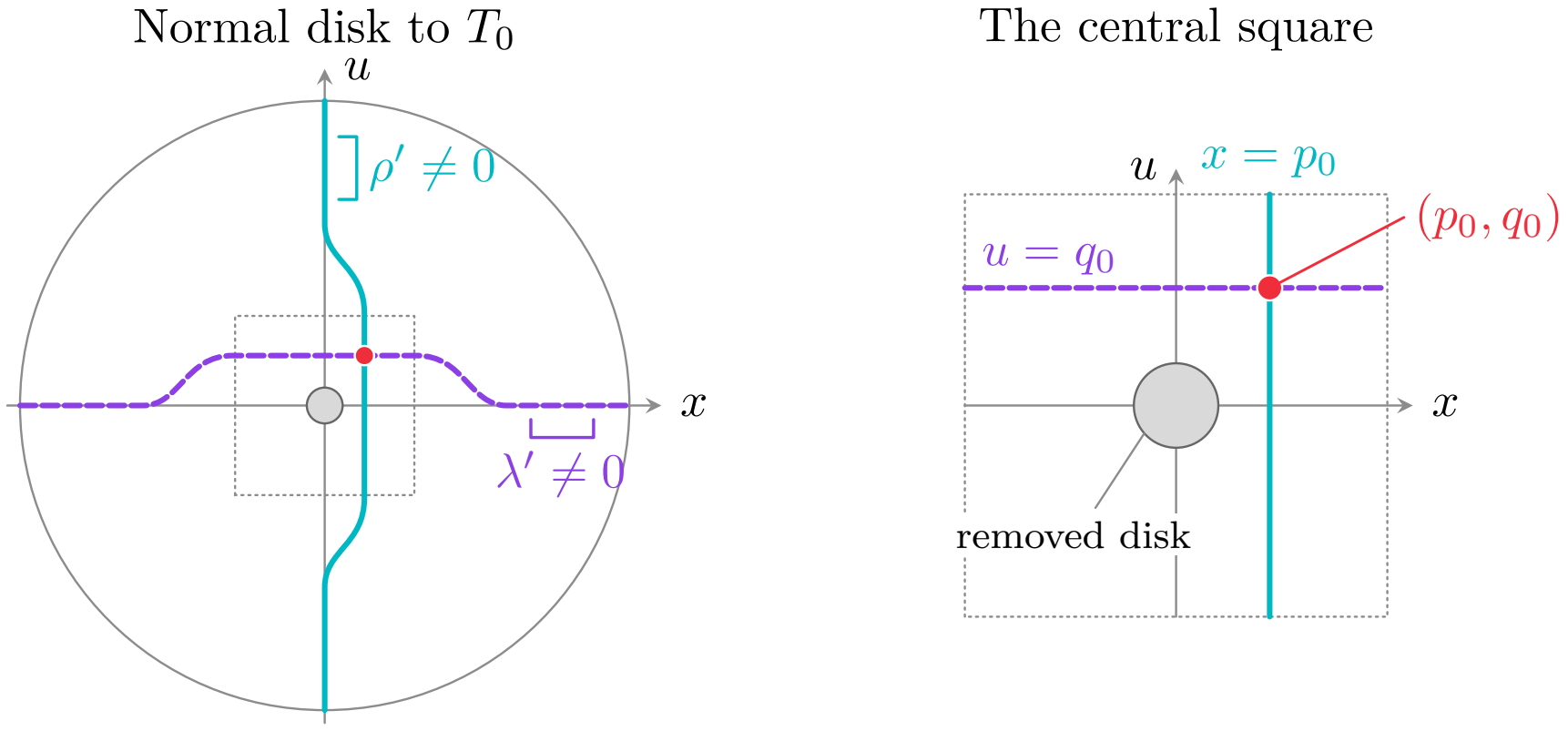
\begin{figure}[htbp]
\centering
\begin{tikzpicture}[x=.93cm,y=.93cm,font=\small,line cap=round,line join=round,
    sphere/.style={draw=curveturquoise,line width=1.15pt},
    pagecurve/.style={draw=curvepurple,line width=1.15pt,dash pattern=on 3.2pt off 1.4pt},
    guide/.style={draw=black!45,line width=.45pt},
    crossing/.style={fill=curvered,draw=white,line width=.45pt}]
  \begin{scope}
    \node at (0,2.94) {Normal disk to \(T_0\)};
    \draw[guide] (0,0) circle[radius=2.38];
    \draw[guide,->,>=stealth] (-2.48,0)--(2.63,0) node[right] {\(x\)};
    \draw[guide,->,>=stealth] (0,-2.48)--(0,2.63) node[right] {\(u\)};
    \filldraw[fill=black!15,draw=black!60,line width=.45pt] (0,0) circle[radius=.14];
    \draw[guide,densely dotted] (-.7,-.7) rectangle (.7,.7);
    \draw[sphere] (0,-2.38)--(0,-1.42)
        .. controls (0,-1.13) and (.31,-1.09) .. (.31,-.72)
        --(.31,.72) .. controls (.31,1.09) and (0,1.13) .. (0,1.42)--(0,2.38);
    \draw[pagecurve] (-2.38,0)--(-1.42,0)
        .. controls (-1.13,0) and (-1.09,.39) .. (-.72,.39)
        --(.72,.39) .. controls (1.09,.39) and (1.13,0) .. (1.42,0)--(2.38,0);
    \draw[crossing] (.31,.39) circle[radius=2pt];
    \draw[curveturquoise,line width=.65pt] (.11,1.61)--(.25,1.61)--(.25,2.10)--(.11,2.10);
    \node[right,text=curveturquoise,inner sep=2pt] at (.26,1.86) {\(\rho'\ne0\)};
    \draw[curvepurple,line width=.65pt] (1.61,-.11)--(1.61,-.25)--(2.10,-.25)--(2.10,-.11);
    \node[below,text=curvepurple,inner sep=2pt] at (1.84,-.27) {\(\lambda'\ne0\)};
  \end{scope}
  \begin{scope}[shift={(6.65,0)}]
    \node at (0,2.94) {The central square};
    \draw[guide,densely dotted] (-1.65,-1.65) rectangle (1.65,1.65);
    \draw[guide,->,>=stealth] (-1.65,0)--(1.85,0) node[right] {\(x\)};
    \draw[guide,->,>=stealth] (0,-1.65)--(0,1.85) node[left] {\(u\)};
    \filldraw[fill=black!15,draw=black!60,line width=.45pt] (0,0) circle[radius=.33];
    \draw[sphere] (.731,-1.65)--(.731,1.65);
    \draw[pagecurve] (-1.65,.919)--(1.65,.919);
    \draw[crossing] (.731,.919) circle[radius=2.6pt];
    \node[above,text=curveturquoise,inner sep=2pt] at (.731,1.70) {\(x=p_0\)};
    \node[above right,text=curvepurple,inner sep=2pt] at (-1.60,.94) {\(u=q_0\)};
    \draw[curvered,line width=.55pt] (.81,.96)--(1.78,1.47);
    \node[right,text=curvered,inner sep=2pt] at (1.78,1.47) {\((p_0,q_0)\)};
    \draw[guide] (-.25,-.22)--(-.63,-.80);
    \node[below,fill=white,inner sep=1.5pt,font=\scriptsize] at (-.80,-.84) {removed disk};
  \end{scope}
\end{tikzpicture}
\caption{Projections of the two annuli to the \((x,u)\)-disk. The solid turquoise arc is \(x=p(u)\) and the dashed purple arc is \(u=q(x)\). The brackets mark the intervals of angular winding. In the central square both arcs miss the shaded disk and meet at \((p_0,q_0)\), where both winding functions vanish.}\label{fig:normal-arcs}
\end{figure}

Inside this smaller disk replace the two cylinders by the annuli
\[
 (u,\theta)\longmapsto(k\rho(u),\theta,p(u),u),\qquad
 (x,s)\longmapsto(s,j\lambda(x),x,q(x)),\qquad k,j\in\Z .
\]
Choose smooth bump functions \(p,q\) with values in \([0,\epsilon)\), equal to positive constants \(p_0,q_0\) on \([-\epsilon,\epsilon]\) and zero near the ends. The functions \(\rho,\lambda\) increase from zero to one on intervals on the positive axes beyond the supports of these functions. All modifications lie in the straightened disk. Each annulus agrees with its original ends and is embedded. Its symplectic area form is exactly \(du\wedge d\theta\) or \(dx\wedge ds\), respectively. Figure~\ref{fig:normal-arcs} shows the projections of the annuli and the intervals on which their angular coordinates wind. Both annuli miss a fixed smaller tube about \(T_0\) for all \(j,k\). Use this tube to define \(M\).

The equations \(x=p(u)\), \(u=q(x)\) force a crossing of the normal arcs to lie in the central square, where they have exactly one solution \((p_0,q_0)\). At that crossing the angles determine a single point, and the tangent planes are the two symplectically orthogonal coordinate planes. Consequently the resulting sphere \(S_k\) and genus-two surface \(P_j\) in \(M\) meet transversely once, positively, for every \(k,j\).

\subsection*{The integral classes}
Orient the longitude torus by \(ds\wedge d\theta\) and give its class \(\tau\) this orientation. For each surface, the original annulus and its modification agree at the ends of the winding interval. Their difference lies over a contractible subset of the punctured normal disk; hence its class is determined by the degree of projection to the longitude torus. On the sphere annulus the pullback of \(ds\wedge d\theta\) is \(k\rho'(u)\,du\wedge d\theta\). On the genus-two annulus it is \(j\lambda'(x)\,ds\wedge dx=-j\lambda'(x)\,dx\wedge ds\). With the symplectic orientations of the two annuli, the degrees are therefore \(k\) and \(-j\), respectively. Hence
\[
           [S_k]=[S_0]+k\tau,\qquad [P_j]=[P_0]-j\tau .
\]

Before surgery \(S_0\) is isotopic to \(R\) and \(P_0\) to a regular fiber. The isotopies may pass through \(T_0\). On \(M\) the canonical class is the same for the two fillings because their symplectic tangent bundles agree there. For a closed oriented surface in the interior of \(M\), a Thom class supported in a tubular neighborhood gives its Poincar\'e dual in either filling. The two duals thus have the same restriction to \(M\). The restriction to \(M\) of \(\PD[P_0]-\PD F\) vanishes, by comparison with an untouched fiber before surgery. The same comparison gives
\[
             (K_X-2\PD[S_0]-7\PD F)|_M=0 .
\]
Excision and the Thom isomorphism identify \(H^2(X,M;\Z)\) with \(H^0(T^2;\Z)\), whose generator maps to \(\PD\tau\) up to sign. Thus for some \(a,h\in\Z\)
\[
        [P_0]=F+a\tau,\qquad \kappa=2[S_0]+7F+h\tau .
\]
It follows that \([P_j]=F+(a-j)\tau\) for every \(j\in\Z\).

\begin{proof}[Proof of Theorem B]
Reducing the second equality modulo two gives \(h\tau=\kappa-F\ne0\), since the general fiber is noncharacteristic by Proposition~\ref{prop:characteristic}. It follows that \(h\) is odd and \(\tau\) is nonzero modulo two. Since \(H_2(X;\Z)\) is torsion free, \(\tau\) has infinite order. For odd \(\ell\), the integer \(k=(h-7\ell)/2\) determines the sphere \(D_\ell=S_k\). Taking \(j=a-\ell\) gives \(G_\ell=P_j\) in the class \(F+\ell\tau\), and hence
\[
        \kappa-2[D_\ell]=7[G_\ell],\qquad [D_\ell]\cdot[G_\ell]=1 .
\]
The second equality makes \([G_\ell]\) primitive; hence the divisibility in the first equality is exactly seven. For even \(\ell\), \(\kappa-7(F+\ell\tau)\) reduces to the nonzero class \(\kappa-F\) modulo two and cannot be twice an integral class.

Before winding, the surfaces have the same symplectic areas as \(R,P\) before surgery. Winding preserves those areas, and the form on \(M\) is unchanged. In the canonical normalization the areas are therefore \(K_{\Xs}\cdot[R]=1\) and \(K_{\Xs}\cdot[P]=2\). Symplectic adjunction on \(X\) gives \(D_\ell^2=-3\) and \(G_\ell^2=0\). Distinct odd values of \(\ell\) give distinct classes of both surfaces because \(\tau\) has infinite order.
\end{proof}

\subsection*{The complements}
Let \(Z\) denote either \(R\cup P\) on the special surface or \(D_\ell\cup G_\ell\) on the general surface, and let \(C\) be the complement of the interior of a regular neighborhood of \(Z\) in its ambient surface \(V\). On either complement \(K_V|_C=0\), since the two components support its Poincar\'e dual. The canonical symplectic form is therefore exact on \(C\). The two component classes span a sublattice \(L\subset H_2(V;\Z)\). Excision and duality identify \(H_i(V,C;\Z)\) with \(H^{4-i}(Z;\Z)\). The map from \(H_2(V;\Z)\) to \(H^2(Z;\Z)=\Z^2\) gives the intersection numbers with the two components. On \(L\) it has matrix \(\left(\begin{smallmatrix}-3&1\\1&0\end{smallmatrix}\right)\), hence is onto. Since \(H_3(V;\Z)=H_1(V;\Z)=0\) and \(H^1(Z;\Z)=\Z^4\), the pair sequence gives
\[
 H_1(C;\Z)=0,\qquad
 0\longrightarrow\Z^4\longrightarrow H_2(C;\Z)
       \longrightarrow L^\perp\longrightarrow0.
\]
Theorem~B uses the marking of the surgery and requires no identification of these embeddings with the images under \(\Phi\). A symplectic identification of the two configurations on the closed surfaces would also have to identify their complements with compatible boundary maps. Such an identification remains open.

\section{Lagrangian spheres on the general Horikawa surface}\label{sec:lagrangian}
Throughout this section \(d\) is an integer with \(d\ge2\). On \(Y=\PP^1_y\times\PP^1_x\) we use the convention \(\mathcal O(a,b)=\operatorname{pr}_y^*\mathcal O(a)\otimes\operatorname{pr}_x^*\mathcal O(b)\). For a smooth double cover \(\pi:X\to Y\) branched over a curve of bidegree \((6,2d+4)\), the two projections induce the maps \(f=\operatorname{pr}_x\pi\) and \(p=\operatorname{pr}_y\pi\). The regular fiber of \(f\) is a curve of genus two. We identify fiber classes with their Poincaré duals
\[
     F=c_1(f^*\mathcal O(1)),\qquad H=c_1(p^*\mathcal O(1)).
\]
The double-cover formula gives \(K_X=dF+H\), which is ample, and \(F^2=H^2=0\), \(F\cdot H=2\). A canonical Kähler form is a Kähler form representing \(K_X\). The ruling degree of an oriented sphere \(L\) is \(F\cdot[L]\).

\begin{theorem}\label{th:sections}
For every integer \(d\ge2\) there is a smooth branch curve of bidegree \((6,2d+4)\) and a deck-invariant canonical Kähler form on its double cover for which \(f\) has two embedded Lagrangian sphere sections \(L_+,L_-\). They are exchanged by the deck involution, and
\[
 F\cdot L_\pm=1,\qquad H\cdot L_\pm=-d,\qquad
 L_\pm^2=-2,\qquad L_+\cdot L_-=-(2d-2).
\]
They meet transversely in exactly \(2d-2\) points. Every smooth cover of the same bidegree, with any canonical Kähler form, contains a pair of Lagrangian spheres with these intersection numbers.
\end{theorem}

Taking \(d=2r-2=4m\) gives branch bidegree \((6,4r)\), as in Section~\ref{sec:models}. In particular \(d=4\) gives \(\Xg(3)\), Auroux's \(X_1\). A vanishing sphere obtained by varying the branch curve over the fixed \(Y\) has ruling degree zero. The two sections in Theorem~\ref{th:sections} have degree one.

\subsection*{A branch curve and its lifted sections}
Choose an antiholomorphic map \(\phi:\PP^1_x\to\PP^1_y\) of degree \(-d\) with simple ramification and all critical values among six distinct points \(b_1,\ldots,b_6\). All ramification points have local degree two, although their critical values need not be distinct. For \(d=4\) a generic degree-four rational map composed with conjugation suffices. In every degree take a cyclic isogeny of degree \(d\) between elliptic curves, pass to their quotients by \(u\mapsto-u\), and precompose with complex conjugation. The isogeny is unramified and intertwines the involutions. On the quotients the only possible critical values are the images of the four two-torsion points of the target, and the local degrees are one or two. Complete those four values to a set of six. Riemann--Hurwitz gives exactly \(2d-2\) ramification points. In the six fibers of \(\phi\) there are therefore \(6d-2(2d-2)=2d+4\) distinct regular preimages. Denote their set by \(\mathcal A\) and the set of ramification points by \(\mathcal R\).

For the first Horikawa pair, take \(d=4\) and \(\phi(x)=h(\bar x)\) with
\[
           h(x)=\frac{(x^2+1)^2}{4x(x^2-1)},\qquad
           \{b_1,\ldots,b_6\}=\{0,1,-1,\infty,2,3\}.
\]
The numerators of \(h\), \(h-1\) and \(h+1\) are \((x^2+1)^2\), \((x^2-2x-1)^2\) and \((x^2+2x-1)^2\), respectively, over the common denominator. They give all six simple critical points. The four poles, including infinity, and the eight preimages of \(2,3\) give the twelve regular points in \(\mathcal A\).

Let \(V(x)\) and \(W(y)\) be homogeneous polynomials with simple zeros at \(\mathcal A\) and at the \(b_i\), respectively. The divisor \(VW=0\) is a rectangular grid. Its intersection with the graph of \(\phi\) consists of one node of the grid over each \(a\in \mathcal A\) and one smooth horizontal-branch point over each \(t\in \mathcal R\). We smooth the grid by
\begin{equation}\label{eq:grid}
                      V(x)W(y)+sQ(x,y)=0,\qquad 0<s\ll1.
\end{equation}
The perturbation \(Q\) is a section of \(\mathcal O(6,2d+4)\). Fix \(b_i\) and use affine charts containing all the listed points. Require \(Q(x,b_i)\) to have a double zero at each \(t\in \mathcal R\) with \(\phi(t)=b_i\). At each \(a\in \mathcal A\) with \(\phi(a)=b_i\), choose local holomorphic coordinates \(u,v\) such that the old graph is \(v=\bar u\). With a local trivialization, \((VW)(u,\bar u)=c|u|^2+O(|u|^3)\), \(c\ne0\). Choose \(Q(a,b_i)/c\) real and positive. At the other grid nodes on this horizontal component require \(Q\) to be nonzero.

These conditions are compatible. If the fiber of \(b_i\) has \(r_i\) ramification points and \(n_i\) regular points, then \(2r_i+n_i=d\). After factoring out the specified double zeros there is room to interpolate the \(n_i\) values. The remaining freedom allows nonzero evaluation at the other grid points, since none is imposed as a zero. Interpolation in \(y\) at the six values gives a single section \(Q\). Since it is nonzero at every grid node, \eqref{eq:grid} is smooth for all small \(s>0\). Indeed in coordinates in which the central equation is \(uv=0\) the critical point of the perturbed local defining function has critical value \(sQ(0,0)+O(s^2)\). Compactness and smoothness away from the nodes give the assertion elsewhere. At a node lying on the old graph the real part of the left side divided by \(c\) is positive on the graph in a small disk, by the choices of the leading terms \(|u|^2\) and \(sQ(a,b_i)/c\).

At \(t\in \mathcal R\) use holomorphic coordinates in which the old graph is \(v=\bar u^2\). The perturbed horizontal branch is \(v=h_s(u)\) in a fixed bidisk. The implicit function theorem and the double zero prescribed above give \(h_s(0)=h'_s(0)=0\), \(h_s=O(s|u|^2)\) and \(h'_s=O(s|u|)\). With a fixed cutoff \(\chi\) equal to one near zero and supported in this disk, replace the graph by
\[
                         v=\bar u^2+\chi(u)h_s(u).
\]
Use disjoint disks in the source and denote the resulting smooth map by \(\psi\). Its degree is \(-d\). It reverses orientation with nonsingular derivative away from \(\mathcal R\). In fact its two Wirtinger derivatives on a modified disk have sizes \(O(s|u|)\) and \(2|u|+O(s|u|)\), respectively. The graph meets the perturbed branch exactly at the points over \(\mathcal R\). On each modified disk its difference from \(h_s\) is \(\bar u^2-(1-\chi)h_s(u)\), nonzero for \(u\ne0\). Near the nodes over \(\mathcal A\), the graph is unchanged and the positivity estimate above excludes intersections. On the compact part of the old graph outside the chosen neighborhoods of \(\mathcal A\) and \(\mathcal R\), the unperturbed defining section is nowhere zero and remains nonzero for sufficiently small \(s\).

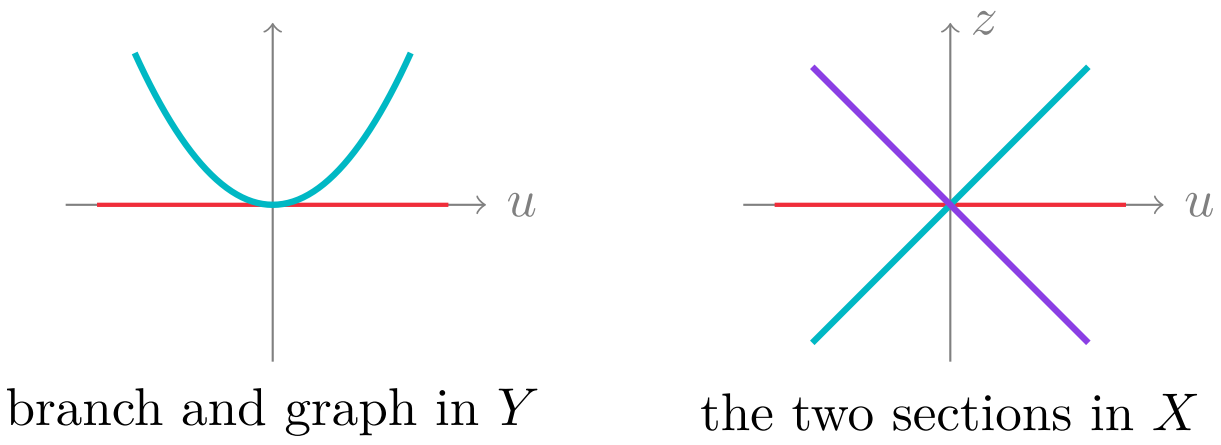
\begin{figure}[htbp]
\centering
\begin{tikzpicture}[scale=.83,font=\small]
\begin{scope}[xshift=-2.7cm]
\draw[->,gray] (-1.65,0)--(1.7,0) node[right] {\(u\)};
\draw[->,gray] (0,-1.25)--(0,1.45);
\draw[curvered,thick] (-1.4,0)--(1.4,0);
\draw[curveturquoise,very thick,domain=-1.1:1.1,samples=55] plot (\x,{\x*\x});
\node at (0,-1.65) {branch and graph in \(Y\)};
\end{scope}
\begin{scope}[xshift=2.7cm]
\draw[->,gray] (-1.65,0)--(1.7,0) node[right] {\(u\)};
\draw[->,gray] (0,-1.25)--(0,1.45) node[right] {\(z\)};
\draw[curvered,thick] (-1.4,0)--(1.4,0);
\draw[curveturquoise,very thick] (-1.1,-1.1)--(1.1,1.1);
\draw[curvepurple,very thick] (-1.1,1.1)--(1.1,-1.1);
\node at (0,-1.65) {the two sections in \(X\)};
\end{scope}
\end{tikzpicture}
\caption{Real slices at a quadratic contact. At left, the graph (turquoise) meets the branch curve (red) in the coordinates \((u,v-h_s(u))\). At right, its lifts \(z=\bar u\) (turquoise) and \(z=-\bar u\) (purple) meet on the ramification curve (red).}\label{fig:lagsections}
\end{figure}

The double cover of the punctured graph has trivial monodromy, since the local winding about each puncture is even. It therefore admits two sections over the complement of \(\mathcal R\). Locally the cover has coordinates \((u,z)\) with \(z^2=v-h_s(u)\), after taking a holomorphic square root of a nonvanishing unit. The sections extend by \(z=\bar u\) and \(z=-\bar u\) on a smaller disk. They are smooth embeddings exchanged by the deck involution. Their only intersections are the \(2d-2\) ramification points, where they are transverse (Figure~\ref{fig:lagsections}). Each local intersection has sign \(-1\), since the difference of the two graphs is orientation reversing. Denote the embeddings by \(j_\pm\). Then \(f j_\pm=\mathrm{id}\) and \(p j_\pm=\psi\).

\subsection*{A K\"ahler form in the canonical class}
Let \(\mu\) be a positive area form of integral one on \(\PP^1_y\). The form \(-\psi^*\mu\) on \(\PP^1_x\) is positive away from \(\mathcal R\) and vanishes at \(\mathcal R\). The closed real \((1,1)\)-form
\[
                    \Omega_0=p^*\mu+ f^*(-\psi^*\mu)
\]
is semipositive, represents \(K_X\), and vanishes on both sections. The type assertion uses only the fact that each base is a complex curve.

Choose a deck-invariant Kähler form \(\beta\) with \([\beta]=K_X\) such that
\(\nu=j_+^*\beta=j_-^*\beta\) is negative at all points of \(\mathcal R\), with the complex orientation on the base. Choose a deck-invariant Kähler representative by averaging. Near each marked point use the coordinates \((u,z)\) above and choose an invariant potential. Subtract its pluriharmonic terms through second order such that its quadratic part is positive Hermitian. For sufficiently small \(\eta>0\), this quadratic part dominates the form \(q=\eta(|u|^2+2|z|^2)\). On a small ball take a smooth regularized maximum of the old potential and \(q+c\) for a small \(c>0\). Choose the regularization width smaller than the strict gaps at the center and on the boundary. The potential agrees with \(q+c\) near the center and with the old potential near the outer boundary, and remains strictly plurisubharmonic and invariant. Since \(z=\pm\bar u\), its induced form on either oriented section is strictly negative at the center.

The integral of \(\nu\) is zero, since \(K_X\cdot j_{+*}[\PP^1]=d-d=0\). Consequently
\[
 B=\beta-f^*\nu,\qquad
 \omega_\epsilon=\frac{\Omega_0+\epsilon B}{1+\epsilon}
\]
are closed forms of type \((1,1)\) in the canonical class, and \(B\) vanishes on both sections. For a nonzero tangent vector over \(x\notin \mathcal R\), being null for \(\Omega_0(v,Jv)\) implies \(df(v)=0\); hence \(B(v,Jv)=\beta(v,Jv)>0\). Over \(x\in \mathcal R\), negativity of \(\nu_x\) implies \(B(v,Jv)>0\) for every nonzero tangent vector. On the compact unit tangent bundle \(B\) is thus strictly positive on the zero set of \(\Omega_0(v,Jv)\). By compactness, \(B\) remains positive in a neighborhood of this set, while \(\Omega_0\) has a positive lower bound on its complement. Consequently, \(\omega_\epsilon\) is Kähler for sufficiently small \(\epsilon>0\). Both sections are Lagrangian for this one form. Their squares are \(-\chi(S^2)=-2\) by the Lagrangian normal bundle formula.

The branch sections with smooth zero divisor form the complement of the discriminant in \(H^0(Y,\mathcal O(6,2d+4))\), a connected open set. Over a path in this open set the double covers form a smooth proper family, with the pullback of \(\mathcal O(1,d)\) relatively ample. Choose a smooth family of fiberwise Kähler forms representing its first Chern class, for example from relative projective embeddings locally along the path and a partition of unity in the parameter. In an Ehresmann trivialization their cohomology classes are constant. Moser transport, with convex interpolation to the prescribed Kähler forms at the ends, gives a symplectomorphism preserving the homology classes \(F,H\) under continuation. The spheres are sections of \(f\) on the constructed cover, and their ruling degrees are preserved under Moser transport. This proves the last assertion of Theorem~\ref{th:sections}.

\subsection*{Ruling degrees and integral generation}
For \(d=4\), equip the general surface with a canonical Kähler form invariant under its deck involution \(\iota\). An oriented Lagrangian sphere of class \(a\) and ruling degree \(n=F\cdot a\) satisfies \(a^2=-2\) and \(H\cdot a=-4n\). Rational transfer for the branched quotient gives
\[
              a+\iota_*a=n(H-4F),\qquad
              a\cdot\iota_*a=2-8n^2.
\]
The invariant rational cohomology is the pullback from \(Y\), and the coefficients follow by pairing with \(F,H\). The group \(H_2(X;\Z)\) is torsion-free by simple connectivity and Poincar\'e duality; hence the identity holds integrally. Squaring it gives the second equality. The Dehn twist in the sphere acts by \(x\mapsto x+(x\cdot a)a\) by the Picard--Lefschetz formula \cite[Lemma~2.5, p.~12]{SeidelThesis}. Applying it to the deck translate gives another embedded Lagrangian sphere, of degree \(n(3-8n^2)\). Starting with a degree-one section from Theorem~\ref{th:sections}, iteration gives spheres of unbounded absolute ruling degree, beginning with \(1,5,985,\ldots\). The calculation for the two initial sections gives intersection \(-6\), independently of the local sign computation.

To obtain every ruling degree we use four nodes of the grid in \eqref{eq:grid}. For sufficiently small \(s>0\), consider the smooth double cover \(X_s\) for \(d=4\) with the canonical Kähler form \(\omega=\omega_\epsilon\) constructed above. We orient the four vanishing spheres by their intersections with the section \(L_+\), whose class we denote by \(a\).

\begin{lemma}\label{lem:four-vanishing}
Choose four of the twelve grid nodes lying on the graph of \(\phi\). The vanishing classes \(v_1,\ldots,v_4\in H_2(X_s;\Z)\) at these nodes are represented by embedded \(\omega\)-Lagrangian spheres. They can be oriented such that \(a\cdot v_i=1\) for every \(i\). Furthermore, \(v_i^2=-2\), \(F\cdot v_i=0\), and \(v_i\cdot v_j=0\) for \(i\ne j\).
\end{lemma}
\begin{proof}
At a chosen node use coordinates in which the original graph is \(v=\bar u\). The modification defining \(L_+\) is supported away from this node. Absorbing a holomorphic unit into the cover coordinate gives \(z^2=uv+s q(u,v)\), with \(q_0=q(0,0)>0\) by the choice of \(Q\). Rescale \((u,v,z)=\sqrt s\,(U,V,Z)\). On compact sets the smooth fiber tends to \(Z^2=UV+q_0\), and the chosen sheet tends in \(C^1\) to one of the graphs \(V=\bar U\), \(Z=\pm\sqrt{|U|^2+q_0}\). The vanishing sphere \(V=-\bar U\), \(Z\in\mathbb R\), meets that sheet only at \(U=V=0\) and the corresponding \(Z=\pm\sqrt{q_0}\). Its tangent plane and that of the sheet are transverse there. Trivialize the nearby rescaled fibers over a compact neighborhood of the sphere. The transverse intersection persists as a unique point near the original crossing by the implicit function theorem. The complement of a small neighborhood of this crossing in the sphere is compact and disjoint from the limiting sheet; hence the \(C^1\) convergence excludes further intersections for small \(s\). The continued sphere generates the local Milnor homology and has intersection number \(\pm1\) with \(a\). Use this pairing to orient \(v_i\). Disjoint Milnor neighborhoods give \(v_i\cdot v_j=0\) for \(i\ne j\), and each neighborhood projects into a disk in the ruling base, giving \(F\cdot v_i=0\).

Allow \(s\) to vary in a small complex disk about zero. The double covers form a proper family whose total space is smooth at every grid node, since \(Q\) is nonzero there. In the local equation the projection to the disk has a nondegenerate complex Hessian at the node. The pullback of \(\mathcal O(1,4)\) from \(Y\) is relatively ample and restricts to the canonical bundle on \(X_s\). A relative projective embedding by a high power gives a Kähler form on the total space after dividing the Fubini--Study form by that power and adding a positive form from the disk. Denote its restriction to \(X_s\) by \(\eta\). Over the radial path from \(s\) to zero, Donaldson's gradient-flow construction, as presented in Seidel's thesis \cite[second proof of Proposition~4.2, pp.~20--22]{SeidelThesis}, gives a thimble at each chosen critical point. The four chosen nodes have the same critical value and lie in disjoint Milnor neighborhoods. For sufficiently small \(s>0\), the local construction in each neighborhood gives an embedded \(\eta\)-Lagrangian boundary sphere in the same smooth fiber \(X_s\). Each sphere generates the integral second homology of its local smooth fiber. Its image in \(H_2(X_s;\Z)\) is therefore \(\pm v_i\). Orienting the sphere to have intersection \(+1\) with \(a\) gives \(v_i\).

Both \(\eta\) and \(\omega\) are Kähler forms on the fixed complex surface \(X_s\) in the class \(K_{X_s}\). Their convex interpolation gives, by Moser's theorem, a symplectomorphism \((X_s,\eta)\to(X_s,\omega)\) isotopic to the identity. Its images of the four spheres represent the same \(v_i\); hence their pairings with the fixed class \(a\) persist. Each has square \(-2\) by the Lagrangian normal bundle formula.
\end{proof}

For the oriented classes \(v_1,\ldots,v_4\) of Lemma~\ref{lem:four-vanishing}, consider
\[
   \delta=2a+v_1+v_2+v_3+v_4,\qquad u=\delta-v_1.
\]
Then \(\delta\) is perpendicular to \(a,v_1,\ldots,v_4\) and \(F\cdot\delta=2\). A Dehn twist about a Lagrangian sphere of class \(b\) acts on homology by the reflection \(r_b(x)=x+(x\cdot b)b\). Applying the corresponding twists to \(L_+\) therefore gives an embedded Lagrangian sphere of class \(u=r_a r_{v_2}r_{v_3}r_{v_4}(a)\). For \(x\) in the span of \(a,v_1,\ldots,v_4\), put \(m=x\cdot v_1\). Since \(u=\delta-v_1\) and \(v_1^2=-2\), we have \((x+mv_1)\cdot u=m\). Hence
\[
   r_u r_{v_1}(x)=x+mv_1+mu=x+m\delta.
\]
As \(\delta\cdot v_1=0\), the \(k\)-th power sends \(x\) to \(x+km\delta\) for every \(k\in\Z\). For \(x=a,v_1,u\) the values of \(m\) are \(1,-2,2\), respectively. Since \(F\cdot\delta=2\), the resulting spheres have degrees \(1+2k,-4k,2+4k\). These three arithmetic progressions exhaust \(\Z\). The Moser transport in the proof of Theorem~\ref{th:sections} preserves the ruling class \(F\). It therefore carries these spheres, with their ruling degrees, to every smooth cover of bidegree \((6,12)\) equipped with any prescribed canonical Kähler form.

\begin{proposition}\label{prop:span}
On the general member of the first pair, the subgroup of integral second homology generated by embedded Lagrangian spheres is \(K_X^\perp\).
\end{proposition}
\begin{proof}
For \(M=\mathcal O(3,6)\) on \(Y\), choose a generic affine pencil \(s_0+t s_1\) of sections of \(M^2\). The double covers in the pencil form the family
\[
  Z=\{(y,w,t): w\in M_y,\ w^2=s_0(y)+t s_1(y),\ t\in\mathbb C\},
  \qquad q:Z\longrightarrow Y .
\]
The map \(Z\to\mathbb C\) is proper, since \(Z\) is finite over \(Y\times\mathbb C\). Its total space is smooth and each singular fiber has just one ordinary node. A general pencil in the system \(|M^2|\) has smooth transverse base locus and meets the discriminant transversely at its one-node locus. This also follows from independence of the two-point first jets and of single-point second jets for \(\mathcal O(6,12)\). The ordinary node in the branch lifts to an ordinary double point in the surface. Take a large disk containing all critical values. Radial transport retracts the total space onto the inverse image of the disk. Over the disk its total space is obtained up to homotopy from a regular fiber \(X\) by attaching real three-dimensional Lefschetz thimbles. The exact sequence of the pair therefore identifies the kernel of \(H_2(X;\mathbb Z)\to H_2(Z;\mathbb Z)\) with the subgroup generated by the vanishing spheres \cite{Seidel}. To realize the vanishing spheres for a Kähler form in the canonical class, use the relatively ample bundle \(q^*\mathcal O(1,4)\) on the family. A sufficiently high power gives relative projective embeddings. Divide the resulting Fubini--Study form by that power and add a sufficiently large form from the base to obtain a Kähler form over the disk. Its restriction to \(X\) represents \(K_X\). Transport within the smooth branch family and Moser's theorem identify the resulting classes with classes on the model of Theorem~\ref{th:sections}.

We claim that \(q_*:H_2(Z;\mathbb Z)\to H_2(Y;\mathbb Z)\) is an isomorphism. Away from the divisor \(D=\{s_1=0\}\), the pair \((y,w)\) determines \(t\). Thus \(q\) restricts over \(Y\setminus D\) to a line bundle projection. The inverse image \(E=q^{-1}D\) is \(\widetilde D\times\mathbb C\), where \(\widetilde D\to D\) is the double cover branched simply at the nonempty intersection \(\{s_0=s_1=0\}\). The curve \(D\) and its branched double cover are smooth and connected. The induced map \(H_1(E)\to H_1(D)\) is onto over \(\mathbb Z\). Represent a loop off the branch points and, if its lift changes sheets, insert a based meridian of one branch point. The altered loop has a closed lift and represents the original homology class downstairs.

The normal line of \(E\) is the pullback of the normal line of \(D\), with their complex orientations. At a base point use \(a=s_0\), \(b=s_1\) as local coordinates after trivializing \(M^2\). In \(Z\) one has \(a=w^2-tb\). The common normal coordinate \(b\) shows that \(q\) has degree \(+1\) on oriented normal disks, even at a ramification point of \(\widetilde D\to D\). Under the integral Thom isomorphisms the map \(H_0(E;\Z)\to H_0(D;\Z)\) thus sends the generator to the generator. Apply these isomorphisms to the long exact sequences of the complements. The segment for \(Z\) is
\[
 H_1(E)\longrightarrow H_2(Z\setminus E)\longrightarrow H_2(Z)
       \longrightarrow H_0(E)\longrightarrow H_1(Z\setminus E).
\]
Its map to the corresponding segment for \(Y,D\) is surjective on the first group and an isomorphism on the second, fourth and fifth. By exactness, \(q_*\) is an isomorphism. Writing \(\pi=q\circ i\), where \(i:X\hookrightarrow Z\) is the inclusion of the regular fiber, we obtain \(\ker\pi_*=\ker i_*\) over \(\Z\). It follows that the integral kernel of \(\pi_*:H_2(X)\to H_2(Y)\) is generated by canonical Lagrangian spheres.

Finally, for \(v\in K_X^\perp\) we have \(H\cdot v=-4(F\cdot v)\). The class \(v-(F\cdot v)[L_+]\) pairs trivially with both \(F,H\), hence pushes forward to zero on \(Y\). Conversely, integration of the canonical symplectic form over a Lagrangian sphere gives zero. Thus the Lagrangian sphere classes generate \(K_X^\perp\) over \(\Z\).
\end{proof}

\begin{proof}[Proof of \hyperlink{ruling-corollary}{Corollary~D}]\hypertarget{ruling-proof}{}
Identify homology and cohomology by Poincar\'e duality. The two ruling classes \(F,H\) satisfy \(F^2=H^2=0\), \(F\cdot H=2\), and \(K_X=4F+H\). For each \(n\ge1\), Theorem~C gives a Lagrangian sphere of class \(a_n\) with \(F\cdot a_n=n\). Since \(K_X\cdot a_n=0\), we have \(H\cdot a_n=-4n\). Its Dehn twist acts by \(T_n(x)=x+(x\cdot a_n)a_n\) \cite[Lemma~2.5, p.~12]{SeidelThesis}. For \(n=1\), \(T_1(F)=F+a_1\) and \(T_1(H)=H-4a_1\). The unique vector in \(\mathbb QF+\mathbb QH\) with the two pairings of \(a_1\) is \((H-4F)/2\), of square \(-4\). Since \(a_1^2=-2\), both images lie outside this plane.

Let \(F_n=T_n(F)\) and \(H_n=T_n(H)\). Then \(F\cdot F_n=n^2\); hence the \(F_n\) are distinct. In \(\mathbb Q F_n+\mathbb Q H_n\) the only square-zero lines are the two ruling lines, since \(F_n\cdot H_n=2\). The vectors on these lines pairing to \(2\) with \(K_X\) are \(F_n\) and \(H_n/4\), respectively. The latter pairs to \(1/2\) with \(F_n\). Since \(F_n\) is the unique integral square-zero class in its plane with canonical pairing two, the distinctness of the \(F_n\) implies that these planes are pairwise distinct.

Every symplectomorphism fixes \(K_X\). Conversely, an integral class fixed by all the sphere twists pairs to zero with each Lagrangian sphere class, by the reflection formula. By Theorem~C and nondegeneracy of the intersection form over \(\mathbb Q\), such a class belongs to \(\mathbb QK_X\). Since \(K_X\cdot F=2\) and \(K_X\bmod 2=w_2(X)\ne0\), the canonical class is primitive in the torsion-free group \(H^2(X;\Z)\). The integral fixed subgroup is therefore \(\Z K_X\).
\end{proof}

\subsection*{Lagrangian spheres on the special surface}
On \(\Xs(3)\), we identify the ruling fiber \(P\) and the ramification sphere \(R\) with their homology classes. By Section~\ref{sec:winding}, \(P^2=0\), \(R^2=-3\), \(R\cdot P=1\), and \(\PD^{-1}K_{\Xs}=2R+7P\).

\begin{corollary}\label{cor:special-degree}
The ruling degrees of the embedded oriented Lagrangian spheres on \(\Xs(3)\) generate \(2\Z\). In particular there is such a sphere \(L\) with \(P\cdot[L]\equiv2\pmod4\). Its intersection number with \(R\) is an odd multiple of seven.
\end{corollary}
\begin{proof}
For \(v\in K_{\Xs}^\perp\), the identity \(2R\cdot v=-7P\cdot v\) makes \(P\cdot v\) even. The class \(P-2R\) belongs to \(K_{\Xs}^\perp\) and has ruling degree \(-2\). Hence the image of \(K_{\Xs}^\perp\) under pairing with \(P\) is \(2\Z\). The canonical symplectomorphism established in \cite{AAKCanonical} carries the subgroup generated by Lagrangian spheres onto the corresponding subgroup and preserves the symplectic canonical class. Proposition~\ref{prop:span} therefore gives the full \(K_{\Xs}^\perp\) on the special surface. If every sphere had degree divisible by four, its generators could not have image \(2\Z\). For a sphere of degree \(4k+2\), the same identity gives \(R\cdot[L]=-7(2k+1)\).
\end{proof}

Let \(L\subset\Xs(3)\) be an oriented embedded Lagrangian sphere of ruling degree \(e=P\cdot[L]\). Its projection to \(\F_6\) represents \(e(S-f_0)\), where \(S\) is the negative section, \(S^2=-6\), and \(f_0\) is the ruling fiber. Indeed, \(S\) and \(f_0\) pull back to \(2R\) and \(P\), respectively. In a smooth ruled identification \(\mathbb F_6\cong S^2\times S^2\) the classes \(S+3f_0,f_0\) are the two square-zero ruling classes; hence the projected class has coordinates \((e,-4e)\). Reverse the orientation of one factor and orient the sphere to obtain \((|e|,4|e|)\). For \(e\ne0\) the minimal genus of this class is \((|e|-1)(4|e|-1)\) by the symplectic Thom theorem applied to a smooth complex curve of that bidegree \cite[Corollary~1.2, p.~94]{OS}. Thus if the projection is a self-transverse immersion with ordinary double points, it has at least this many double points, since resolving them gives an embedded surface of genus equal to their number. In particular, if \(e\) is nonzero and even, the restriction \(\pi|_L:L\to\F_6\) cannot be an embedding. For \(|e|=2\), a self-transverse immersed projection with ordinary double points must have at least seven.

There is also a local restriction on the map to the base. Suppose the ruling is holomorphic with only ordinary Lefschetz critical points and its restriction to an embedded Lagrangian sphere is holomorphic for some complex structure on that sphere and the given complex structure on the base. At a branch point the derivative of the restriction vanishes. If the ruling is regular there, its kernel is a complex line, which cannot equal a Lagrangian tangent plane. At a Lefschetz point its complex Hessian is nondegenerate. The Lagrangian tangent plane is totally real; hence its complexification maps isomorphically onto the complex tangent space of the surface. The complex-valued Hessian of the restricted map in real coordinates therefore has complex rank two. A holomorphic map of complex curves at a branch point has Hessian of rank one for a simple branch and zero for higher branching. Thus the restriction of the ruling has no holomorphic branch point on the sphere. In particular, the projection of a degree-two Lagrangian sphere to the fixed base cannot be an ordinary holomorphic double cover.

By the canonical symplectomorphism established in \cite{AAKCanonical}, Corollary~\ref{cor:special-degree} implies that \(\Xs(3)\) contains an embedded Lagrangian sphere of degree \(2\) modulo \(4\).

\section*{Acknowledgments}
The authors thank Denis Auroux for reading the manuscript, for his comments and suggestions, and for discussions on the symplectic case. The first author thanks Sai-Kee Yeung, B.~Doug Park, and Clifford H.~Taubes for many stimulating mathematical discussions, and Fabrizio Catanese for illuminating discussions on Horikawa surfaces. He also thanks the Department of Mathematics at Harvard University for its hospitality during his stay as a visiting scholar.

{\setlength{\emergencystretch}{5em}L.~Katzarkov is supported by Simons Foundation grant \mbox{SFI-MPS-T-Institutes-00007697} and the Simons Investigators Award no.~003136. He also acknowledges support from the Ministry of Education and Science of the Republic of Bulgaria under grant \mbox{DO1-239/10.12.2024} and from the National Science Foundation under FRG grants \mbox{DMS-2245099} and \mbox{DMS-2255039}.\par}

\medskip
\noindent\textit{Manuscript preparation.} The authors used an LLM in preparing this paper. Its contributions included revising the exposition, checking notation for consistency, and generating the figures. All mathematical arguments are due to the authors, who have checked all the results and take full responsibility for the mathematical content of the paper.

\enlargethispage{\baselineskip}
\end{document}